\documentclass[11pt]{amsart}
\usepackage[T1]{fontenc}
\usepackage{needspace}
\usepackage{lmodern}
\usepackage[utf8]{inputenc}
\usepackage[english]{babel}
\usepackage{amsmath,amssymb,amsthm,mathtools}
\usepackage[margin=1.05in]{geometry}
\usepackage{microtype}
\usepackage{booktabs}
\usepackage[hidelinks]{hyperref}

\newcommand{\kk}{\mathbb C}
\newcommand{\ZZ}{\mathbb Z}
\newcommand{\Oz}{\operatorname{Oz}}
\newcommand{\Aut}{\operatorname{Aut}}
\newcommand{\ord}{\operatorname{ord}}
\newcommand{\Ad}{\operatorname{Ad}}
\newcommand{\PIdeg}{\operatorname{PIdeg}}
\newcommand{\hdet}{\operatorname{hdet}}
\newcommand{\Tr}{\operatorname{Tr}}
\newcommand{\Gor}{G_{\mathrm{Gor}}}

\theoremstyle{plain}
\newtheorem{theorem}{Theorem}[section]
\newtheorem{proposition}[theorem]{Proposition}
\newtheorem{lemma}[theorem]{Lemma}
\newtheorem{corollary}[theorem]{Corollary}
\theoremstyle{definition}
\newtheorem{remark}[theorem]{Remark}
\newtheorem{example}[theorem]{Example}

\title[Ozone groups and centers in type $B_2$]
{Ozone groups, centers and Gorenstein invariant rings of two-parameter quantized algebras of type $B_2$}
\author{James G\'omez}
\address{Grupo de \'Algebra y An\'alisis, Universidad Pedag\'ogica y Tecnol\'ogica de Colombia, Tunja, Colombia}
\email{james.gomez@uptc.edu.co}
\author{Helbert Venegas}
\address{Universidad Militar Nueva Granada, Bogot\'a, Colombia}
\email{Helbert.venegas@unimilitar.edu.co}

\begin{document}
\begin{abstract}
Let $A=U^+_{r,s}(B_2)$ with $r,s$ roots of unity and $r^2\neq s^2$, and put $n=\ord(rs^{-1})$, $N=\ord(rs)$. Every automorphism of $A$ fixing its center is diagonal and is a product of conjugations by four explicit normal elements. The fixed ring of a finite diagonal group is AS-Gorenstein exactly when the homological determinant $\alpha^3\beta^4$ is trivial. For the ozone group this means $(rs)^{\gcd(2,n)}=1$, and its fixed ring always contains the center strictly. The Nakayama automorphism is conjugation by the inverse of a normal element, so $A$ is Calabi--Yau exactly when $rs=1$. The center is the invariant ring of a finite diagonal action on a commutative complete intersection generated by normal elements of $U_q^+(B_2)$, where $q^2=r/s$. It is Gorenstein if and only if $N\mid n$ and one of $N$, $n/N$ is odd; in that case it is a polynomial ring when $N=n$ and a singular hypersurface otherwise. Gorensteinness of the center and of the ozone fixed ring are independent conditions. For $rs=1$ we find the only relation among the five known generators of the center of $U_q^+(B_2)$, so this center is a hypersurface.
\end{abstract}
\maketitle

\section{Introduction}

The ozone group of an algebra $A$ is the group $\Oz(A)$ of algebra automorphisms that fix the center $Z(A)$ pointwise. Chan, Gaddis, Won and Zhang introduced it to study centers of PI skew polynomial rings and of PI Artin--Schelter regular algebras \cite{CGWZ24,CGWZ25}, and Liu, Wu and Zhu proved that it is abelian for PI AS-regular algebras \cite{LWZ}; see also \cite{Zhu23}. There is also a Poisson version \cite{CGWZ-log}. Centers and normal elements matter for other problems as well, such as Zariski cancellation \cite{TVZ} and unique factorization \cite{LiuWu}. Once $\Oz(A)$ is known, it is natural to ask for the structure of the fixed ring $A^{\Oz(A)}$ and for its relation with $Z(A)$.

Ozone groups are now known for many families: quantum affine spaces and skew polynomial rings \cite{CGWZ24}, PI AS-regular algebras of small dimension \cite{CGWZ25}, down-up and two-parameter quantum Heisenberg algebras \cite{GV-Hpq}, the algebras $B_q(f)$ \cite{GaY,GV-Bq}, $U_q^+(B_2)$ \cite{GV-Uq}, double Ore extensions \cite{Rub26}, quantum cluster algebras and quantum unipotent cells \cite{WY}; related work treats quantum generalized Heisenberg algebras and a family of double Ore extensions of type $(14641)$ \cite{GV-gen,GV-G}. Two-parameter quantum groups were introduced by Benkart and Witherspoon in type $A$ \cite{BW} and by Bergeron, Gao and Hu in types $B$, $C$ and $D$ \cite{BGH}, in both cases as Drinfeld doubles. Most of what is known about the two-parameter algebra $U^+_{r,s}(B_2)$ is for generic parameters. When $r^as^b=1$ only for $a=b=0$, Tang wrote it as an iterated Ore extension, embedded it in a quantum torus by means of a normal element $Z'$ that we use below, computed its derivations and proved that its center is $\kk$ \cite[Theorem~1.1, Corollary~1.2 and Section~1.2]{Tang13}. When $r,s$ are moreover transcendental over $\mathbb Q$, he showed that the normal elements are exactly the scalar multiples of $X_3^mZ'^k$, and that every automorphism is diagonal \cite[Lemma~3.7 and Theorem~3.9]{Tang11}. In the one-parameter case with $q$ not a root of unity, Andruskiewitsch and Dumas showed that the center of $U_q^+(B_2)$ is a polynomial ring $\kk[z,z']$ in two central elements of degrees three and four, that every normal element is central \cite[Lemma~3.1]{AD}, and that the automorphisms stabilizing the ideal $(z)$ are the diagonal ones \cite[Proposition~3.3]{AD}; Launois then proved that all automorphisms are diagonal \cite{Lau07}. At roots of unity the algebra is PI, and the methods are different. Mukherjee and Pandey computed the PI degree and the simple modules \cite{MP}, using normal elements of a subalgebra; one of them is a multiple of the element $Z'$ used here (Remark~\ref{rem:MPnormal}). They do not consider the ozone group, the center or invariant rings.

For $rs=1$, that is for $U_q^+(B_2)$, Bera and Mukherjee found five generators of the center \cite[Theorem~9.2]{BM}: the $n$th powers of three PBW generators, where $n=\ord q^2$, the central element $z$ of degree $(1,2)$, and a central element of degree $(2,2)$ that goes back to \cite[Section~3.1.4]{AD}. Their proof compares leading terms with an associated quantum affine space and uses that $z$ is central. In two parameters the corresponding elements $X_3$ and $Z'$ are only normal, with characters depending on $t=rs$, so central elements have to be built from products of normal elements whose characters cancel. For the full quantum group $U_{r,s}(\mathfrak{so}_{2m+1})$ with $m$ even, which includes $\mathfrak{so}_5$, Hu and Shi described the center through a Harish-Chandra homomorphism for generic parameters \cite{HS14}, and Hu and Wang proved a Harish-Chandra theorem for two-parameter quantum groups of simple Lie algebras of even rank, with parameters algebraically independent over $\mathbb Q$ \cite{HW26}. These results concern the whole quantum group. For the positive part the center is $\kk$ when the parameters are generic \cite{Tang13}, and, to our knowledge, $Z(U^+_{r,s}(B_2))$ at roots of unity with $rs\neq1$ has not been described.

Throughout, $t=rs$, $p=rs^{-1}$, $n=\ord p$, $\delta=\gcd(2,n)$, $h=n/\delta=\ord(p^2)$ and $N=\ord t$. Since $r^2\neq s^2$, $n\geq3$.

The algebra $A=U^+_{r,s}(B_2)$ is generated by $e_1,e_2$ subject to the two Serre relations \eqref{eq:serre}. Both are bihomogeneous in $(e_1,e_2)$, so for $\alpha,\beta\in\kk^\times$ there is an automorphism $\psi_{\alpha,\beta}$ of $A$ with $\psi_{\alpha,\beta}(e_1)=\alpha e_1$ and $\psi_{\alpha,\beta}(e_2)=\beta e_2$. These form a torus $T\cong(\kk^\times)^2$ in $\Aut(A)$, and we call the elements of $T$ diagonal. If $x\in A$ is a nonzero normal element, $\Ad_x$ denotes the automorphism with $xa=\Ad_x(a)\,x$ for all $a\in A$. The PBW generators $X_1,\dots,X_4$ and the normal element $Z'$ that appear below are defined in Section~\ref{sec:pbw}.

\begin{theorem}\label{thm:A}
Let $A=U^+_{r,s}(B_2)$ with $r,s$ roots of unity and $r^2\neq s^2$.
\begin{enumerate}
\item Every ozone automorphism of $A$ is diagonal, and $\Oz(A)$ is generated by the conjugations by the normal elements $X_3$, $Z'$, $X_1^h$ and $X_2^n$. As a group $\Oz(A)\cong\langle t,p^h\rangle\times\langle t^\delta\rangle$, and $(\PIdeg A)^2=hn\,|\Oz(A)|$.
\item For a finite group $G$ of diagonal automorphisms, $A^G$ is AS-Gorenstein if and only if $\hdet$ is trivial on $G$, and $\hdet(\psi_{\alpha,\beta})=\alpha^3\beta^4$. So $A^{\Oz(A)}$ is AS-Gorenstein if and only if $t^\delta=1$; it is AS-regular only when $\Oz(A)$ is trivial.
\item $Z(A)\subsetneq A^{\Oz(A)}$.
\item The Nakayama automorphism of $A$ is $\psi_{t^4,t^{-3}}=\Ad_{(X_3Z')^{-1}}$, for all $r,s$ with $r^2\neq s^2$. So $A$ is Calabi--Yau if and only if $rs=1$.
\end{enumerate}
\end{theorem}

\begin{theorem}\label{thm:B}
In the same setting, $Z(A)$ is isomorphic to the invariant ring of an explicit action of $\ZZ^2$, through a finite quotient, on the complete intersection
\begin{align*}
\mathcal S=\kk[E,F,U,V,x_3,C]/\bigl(C^h-EF-\gamma_2U^{2/\delta},\ x_3^n-F^\delta-\gamma_1UV\bigr)
\end{align*}
of normal elements of $U_q^+(B_2)$, where $q^2=p$ and $\gamma_1,\gamma_2$ are nonzero constants (Section~\ref{sec:fullcenter}). Moreover
\begin{enumerate}
\item $Z(A)$ is Gorenstein if and only if $N\mid n$ and $N$ or $n/N$ is odd;
\item $Z(A)$ is regular if and only if $N=n$, and then it is a polynomial ring;
\item neither Gorensteinness of $Z(A)$ nor AS-Gorensteinness of $A^{\Oz(A)}$ implies the other.
\end{enumerate}
\end{theorem}

Part (1) of Theorem~\ref{thm:A} is proved in Theorems~\ref{thm:rigidity} and~\ref{thm:main} and Corollary~\ref{cor:closed}, and the PI degree agrees with \cite[Theorem~3.2]{MP}. The group can also be obtained from a lattice formula for PI Ore extensions \cite{GV-lattice}, but we do not use it. The commutation relations of $X_3$ and $Z'$ are due to Tang \cite[Lemmas~1.1 and~1.2]{Tang13}. We compute $\Oz(A)$ directly, as the group of conjugations by products of $X_3$, $Z'$, $X_1^h$ and $X_2^n$; for generic parameters there are no normal elements like the last two \cite[Lemma~3.7]{Tang11}. For the generators $X_1,X_2,X_3,Z'$ of a quantum affine subalgebra of $A$, a rigidity statement close to Theorem~\ref{thm:rigidity} can be derived from \cite[Theorem~4.1]{WY}; our proof is direct.

Part (2) is Theorem~\ref{thm:gorenstein} with Corollaries~\ref{cor:ozgorenstein} and~\ref{cor:fixedregular}. That AS-Gorensteinness is equivalent to trivial homological determinant is the criterion of J{\o}rgensen and Zhang \cite{JZ} and of Kirkman, Kuzmanovich and Zhang \cite{KKZ-Hopf}, so for $A$ the work is to compute $\hdet$ on the ozone group. Part (3) is Theorem~\ref{thm:strict} and part (4) is Theorem~\ref{thm:nakayama}. The formula for $\mu_A$ is a special case of a theorem of Goodearl and Yakimov on reversible iterated Ore extensions \cite[Theorem~3.6]{GY}. The new point is that $\mu_A=\Ad_{(X_3Z')^{-1}}$, so $\mu_A\in\Oz(A)$ at roots of unity. When $rs=-1$ and $n$ is even, (2) and (4) give a non-Calabi--Yau algebra whose ozone group has trivial homological determinant. This is a negative answer to \cite[Question~5.2(3)]{CGWZ25}, as in \cite[Example~3.9]{LWZ} and \cite{GV-Hpq}.

Theorem~\ref{thm:B} collects Theorems~\ref{thm:center-model} and~\ref{thm:center-Gorenstein} and Corollary~\ref{cor:independent}. The main tool is the cocycle twist of Hu and Pei \cite{HP1,HP2}: $A$ is a twist of $U_q^+(B_2)$, and its center is spanned by bihomogeneous normal elements of the one-parameter algebra on which the twisted product is again commutative. For $rs=1$ we recover $U_q^+(B_2)$. Its ozone group was computed in \cite{GV-Uq} (see also \cite[Theorem~7.4]{WY} for $q$ of odd order), and Corollary~\ref{cor:BMrelation} gives the only relation among the five generators of \cite{BM}, so $Z(U_q^+(B_2))$ is a hypersurface.

By \eqref{eq:pbw} below, $A$ is a skew PBW extension of $\kk$; centers of such extensions and of their rings of fractions are studied in \cite{LV-center,LV-fractions}. All algebras are over $\kk$.

Section~\ref{sec:pbw} fixes the PBW basis, a quantum torus and four normal elements. Section~\ref{sec:ozone} determines the ozone group and its fixed ring, Section~\ref{sec:homological} treats the homological determinant, the AS-Gorenstein invariant rings and the Nakayama automorphism, and Section~\ref{sec:fullcenter} the center.

\section{PBW basis, quantum torus and normal elements}\label{sec:pbw}

\subsection{PBW relations and a quantum torus}

Let $r,s\in\kk^\times$ with $r^2\neq s^2$. This is the standing hypothesis of \cite{MP}: for $r=\pm s$ the algebra is not PI, even at roots of unity \cite[Remark~2.7 and Appendix]{MP}. The algebra $A=U^+_{r,s}(B_2)$ is generated by $e_1,e_2$ with the $(r,s)$-Serre relations
\begin{equation}\label{eq:serre}
\begin{aligned}
&e_1^2e_2-(r^2+s^2)e_1e_2e_1+r^2s^2e_2e_1^2=0,\\
&e_1e_2^3-(r^2+rs+s^2)e_2e_1e_2^2+rs(r^2+rs+s^2)e_2^2e_1e_2-r^3s^3e_2^3e_1=0 .
\end{aligned}
\end{equation}
It is the positive part of the two-parameter quantum group $U_{r,s}(\mathfrak{so}_5)$ of Bergeron, Gao and Hu \cite[(B6)]{BGH}, with $e_1$ the long simple root; the second relation is their cubic relation multiplied by $-(rs)^3$. For $(r,s)=(q,q^{-1})$ these are, up to sign in the cubic one, the quantum Serre relations of $U_q^+(B_2)$ used in \cite{AD,BM}. Following \cite[Section~1.1]{Tang13} and \cite[Section~2]{MP}, put
\begin{align*}
X_1=e_1,\qquad X_2=e_1e_2-r^2e_2e_1,\qquad X_3=e_2X_2-s^{-2}X_2e_2,\qquad X_4=e_2.
\end{align*}
Then
\begin{equation}\label{eq:pbw}
\begin{aligned}
X_1X_2&=s^2X_2X_1, & X_1X_3&=r^2s^2X_3X_1, & X_1X_4&=r^2X_4X_1+X_2,\\
X_2X_3&=rs\,X_3X_2, & X_2X_4&=s^2X_4X_2-s^2X_3, & X_3X_4&=rs\,X_4X_3,
\end{aligned}
\end{equation}
These are the relations of \cite[Lemma~1.1]{Tang13}, where the last one is written as $X_4X_3=(rs)^{-1}X_3X_4$. The ordered monomials $X_1^iX_2^jX_3^cX_4^m$ form a basis \cite[Theorem~1.1 and Corollary~1.1]{Tang13}, \cite[Section~2.1]{MP}; Tang states this for generic $r,s$, but the iterated Ore presentation below holds for all $r,s$. For convex PBW-type Lyndon bases of two-parameter quantum groups of type $B$, see also \cite{HW10}. So $A$ is a noetherian domain of Gelfand--Kirillov dimension four \cite{LV-GK}, connected graded with $\deg e_1=\deg e_2=1$, and $\ZZ^2$-graded with
\begin{align*}
\deg X_1=(1,0),\quad \deg X_2=(1,1),\quad \deg X_3=(1,2),\quad \deg X_4=(0,1).
\end{align*}
It is the Ore extension $R[X_4;\tau,\partial]$ of the quantum affine space $R$ on $X_1,X_2,X_3$, where, with the convention $X_4a=\tau(a)X_4+\partial(a)$,
\begin{align*}
\tau(X_1)&=r^{-2}X_1, & \tau(X_2)&=s^{-2}X_2, & \tau(X_3)&=(rs)^{-1}X_3,\\
\partial(X_1)&=-r^{-2}X_2, & \partial(X_2)&=X_3, & \partial(X_3)&=0.
\end{align*}

\begin{remark}\label{rem:ore-typo}
The value $\partial(X_1)=-r^{-1}X_2$ appears in the lists of Ore data before \cite[Theorem~1.1]{Tang13} and \cite[Theorem~3.6]{Tang11}, and again in \cite[(2.2)]{MP}. It does not agree with $X_1X_4=r^2X_4X_1+X_2$, which is \cite[Lemma~1.1(4)]{Tang13} and \cite[(2.1)]{MP}; the relation gives $-r^{-2}X_2$.
\end{remark}

From Lemma~\ref{lem:extra-normal} on, $r$ and $s$ are roots of unity, except in Section~\ref{sec:CY}, and $\ell=\operatorname{lcm}(\ord r,\ord s)$. The powers $X_1^\ell,X_2^\ell,X_3^\ell,X_4^\ell$ are central \cite[Remark~2.3]{MP}, and $A$ is free over $\kk[X_1^\ell,X_2^\ell,X_3^\ell,X_4^\ell]$ on the PBW monomials with exponents below $\ell$, so $A$ is PI. Conversely, $A$ is PI only when $r$ and $s$ are roots of unity \cite[Theorem~2.4]{MP}.

In the quotient division ring $Q(A)$ put
\begin{align*}
y=\frac{1}{s^2-r^2}\,X_2X_1^{-1}+\frac{s}{s-r}\,X_3X_2^{-1},\qquad X_4'=X_4-y .
\end{align*}

\begin{lemma}\label{lem:model}
$X_4'X_1=r^{-2}X_1X_4'$, $X_4'X_2=s^{-2}X_2X_4'$ and $X_4'X_3=(rs)^{-1}X_3X_4'$.
\end{lemma}

\begin{proof}
We need $yX_i-\tau(X_i)y=\partial(X_i)$ for $i=1,2,3$. From \eqref{eq:pbw},
\begin{align*}
X_1X_2X_1^{-1}=s^2X_2,\qquad X_1^{-1}X_2=s^{-2}X_2X_1^{-1},\qquad X_1^{-1}X_3=(rs)^{-2}X_3X_1^{-1},
\end{align*}
so $b=X_2X_1^{-1}$ satisfies $bX_1-r^{-2}X_1b=(1-s^2r^{-2})X_2$ and $bX_i=\tau(X_i)b$ for $i=2,3$. Likewise $b'=X_3X_2^{-1}$ satisfies $b'X_2-s^{-2}X_2b'=(1-rs^{-1})X_3$ and $b'X_i=\tau(X_i)b'$ for $i=1,3$. With the coefficients chosen in $y$, these add up to $\partial$.
\end{proof}

Let $R_M\subseteq Q(A)$ be the quantum torus on $X_1^{\pm1},X_2^{\pm1},X_3^{\pm1}$, the localization of $R$ at its monomials. By Lemma~\ref{lem:model}, $X_4'a=\tau(a)X_4'$ for every $a\in R_M$. So $X_4a=\tau(a)X_4'+ya\in R_MX_4+R_M$, and by induction
\begin{align*}
X_4'^m\in X_4^m+\textstyle\sum_{k<m}R_MX_4^k .
\end{align*}
The sum $\sum_{m\geq0}R_MX_4'^m$ is direct. Indeed, if $\sum_{m\leq M}a_mX_4'^m=0$ with $a_M\neq0$, rewrite it in powers of $X_4$ and multiply on the left by a monomial $\mu\in R$ that clears all denominators. This gives a relation $\sum_kd_kX_4^k=0$ in $A$ with $d_k\in R$ and $d_M=\mu a_M\neq0$, against the PBW basis. Hence $R_M[X_4';\tau]\subseteq Q(A)$ is a skew polynomial ring containing $A$, and inverting the normal element $X_4'$ we get that the monomials $X_1^{i}X_2^{j}X_3^{c}X_4'^{m}$ with $(i,j,c,m)\in\ZZ^4$ form a basis of a quantum torus $\mathcal T$ with $A\subseteq\mathcal T\subseteq Q(A)$. In particular $Q(\mathcal T)=Q(A)$. For generic parameters this is the torus of Tang \cite[Proposition~1.4 and Theorem~1.2]{Tang13}. His generators are $T_1=X_1$, $T_2=X_2$, $T_3=X_3$ and $T_4=X_2^{-1}Z'X_1^{-1}$, and Lemma~\ref{lem:z-normal} below gives $T_4=\kappa(rs)^2X_4'$. Item~(3) of \cite[Proposition~1.1]{Tang13} should read $T_1T_4=r^2T_4T_1$, by Lemma~\ref{lem:model}.

\subsection{Four normal elements}\label{sec:normal}

Following Tang \cite{Tang13}, set
\begin{align*}
c=s^{-2}-t^{-1},\qquad W=X_3+cX_2X_4,\qquad Z'=X_1W-s^4WX_1 .
\end{align*}
Using $X_3X_1=t^{-2}X_1X_3$ and $X_2X_4X_1=t^{-2}X_1X_2X_4-r^{-2}X_2^2$, which follow from \eqref{eq:pbw},
\begin{equation}\label{eq:Zexp}
Z'=(1-s^2r^{-2})X_1X_3+c(1-s^2r^{-2})X_1X_2X_4+cs^4r^{-2}X_2^2 .
\end{equation}

\begin{lemma}\label{lem:z-normal}
Let $\kappa=c(1-s^2r^{-2})=(r-s)^2(r+s)/(r^3s^2)$. Then $\kappa\neq0$ and $Z'=\kappa X_1X_2X_4'$. The elements $X_3$ and $Z'$ are normal in $A$, with
\begin{align*}
X_3X_1&=t^{-2}X_1X_3, & X_3X_2&=t^{-1}X_2X_3, & X_3X_4&=t\,X_4X_3,\\
Z'X_1&=t^{-2}X_1Z', & Z'X_2&=X_2Z', & Z'X_3&=t^2X_3Z', & Z'X_4&=t^2X_4Z'.
\end{align*}
So $\Ad_{X_3}=\psi_{t^{-2},t}$ and $\Ad_{Z'}=\psi_{t^{-2},t^2}$.
\end{lemma}

The relations for $Z'$ are in \cite[Lemma~1.2]{Tang13}, for generic $r,s$. The proof below works for all $r,s$ with $r^2\neq s^2$, and it uses the torus because the factorization $Z'=\kappa X_1X_2X_4'$ is needed later.

\begin{proof}
$\kappa\neq0$ because $r\neq\pm s$. The first line is \eqref{eq:pbw}. Next,
\begin{align*}
X_1X_2y=\frac{1}{s^2-r^2}X_1X_2^2X_1^{-1}+\frac{s}{s-r}X_1X_2X_3X_2^{-1}=\frac{s^4}{s^2-r^2}X_2^2+\frac{rs^2}{s-r}X_1X_3,
\end{align*}
so $X_1X_2X_4'=X_1X_2X_4+\frac{rs^2}{r-s}X_1X_3+\frac{s^4}{r^2-s^2}X_2^2$. Multiplying by $\kappa$ gives \eqref{eq:Zexp}. Put $\Pi=X_1X_2X_4'$. Lemma~\ref{lem:model} and \eqref{eq:pbw} give
\begin{align*}
\Pi X_1=t^{-2}X_1\Pi,\qquad \Pi X_2=X_2\Pi,\qquad \Pi X_3=t^2X_3\Pi,\qquad \Pi X_4'=t^2X_4'\Pi .
\end{align*}
Hence conjugation by $\Pi$ multiplies $X_2X_1^{-1}$ and $X_3X_2^{-1}$ by $t^2$, so it multiplies $y$, and therefore $X_4=X_4'+y$, by $t^2$. Since $X_1=e_1$ and $X_4=e_2$ generate $A$, $Z'A=AZ'$.
\end{proof}

\begin{remark}\label{rem:MPnormal}
Mukherjee and Pandey work with $\widetilde W=X_2+(r^2-s^2)X_4X_1=e_1e_2-s^2e_2e_1$ and
\begin{align*}
\widetilde X=\widetilde WX_2-\frac{s^2(r^2-s^2)}{1-rs^{-1}}\,X_3X_1,
\end{align*}
see \cite[(4.1) and (4.3)]{MP}. They show that $\widetilde X$ is central in the subalgebra generated by $X_2$, $\widetilde W$ and $X_3X_1$, and that it is normal in the subalgebra generated by $X_1,X_2,X_3,\widetilde W$, with $\widetilde XX_1=t^{-2}X_1\widetilde X$ and $\widetilde XX_3=t^2X_3\widetilde X$ \cite[Section~4]{MP}. In the PBW basis, using $X_4X_1=r^{-2}X_1X_4-r^{-2}X_2$, $X_4X_2=s^{-2}X_2X_4+X_3$ and $X_3X_1=t^{-2}X_1X_3$,
\begin{align*}
\widetilde X=\frac{r^2-s^2}{r^2s^2}\,X_1X_2X_4+\frac{r+s}{r}\,X_1X_3+\frac{s^2}{r^2}\,X_2^2 .
\end{align*}
By \eqref{eq:Zexp}, $\widetilde X=r(r-s)^{-1}Z'$. Hence $\widetilde X$ is normal in all of $A$, and the two commutation rules of \cite{MP} are those of Lemma~\ref{lem:z-normal}.
\end{remark}

\begin{lemma}\label{lem:extra-normal}
$X_1^h$ and $X_2^n$ are normal, with $\Ad_{X_1^h}=\psi_{1,r^{2h}}$ and $\Ad_{X_2^n}=\psi_{s^{-2n},s^{2n}}$.
\end{lemma}

\begin{proof}
By induction on $m\geq1$ (see also \cite[Lemma~2.2(2),(4)]{MP}),
\begin{align*}
X_1^mX_4&=r^{2m}X_4X_1^m+c_mX_2X_1^{m-1}, & c_{m+1}&=r^{2m}+s^2c_m,\ c_1=1,\\
X_2^mX_4&=s^{2m}X_4X_2^m-d_mX_3X_2^{m-1}, & d_{m+1}&=s^{2m+2}+rs\,d_m,\ d_1=s^2,
\end{align*}
so $c_m=(r^{2m}-s^{2m})/(r^2-s^2)$ and $d_m=s^{2m}(1-p^m)/(1-p)$. Since $h=\ord(r^2s^{-2})$ and $n=\ord p$, $c_h=0$ and $d_n=0$. The other generators skew-commute with $X_1^h$ and $X_2^n$ by \eqref{eq:pbw}, and on $e_1=X_1$, $e_2=X_4$ we read off the two diagonal maps.
\end{proof}

\begin{remark}\label{rem:generic-normal}
For $r,s$ transcendental over $\mathbb Q$ with $r^as^b=1$ only for $a=b=0$, every normal element of $A$ is a scalar multiple of $X_3^mZ'^k$ \cite[Lemma~3.7]{Tang11}, and every automorphism multiplies $X_3$ and $Z'$ by scalars \cite[Lemma~3.9]{Tang11}. So the conjugations by normal elements form the rank-two group generated by $\Ad_{X_3}=\psi_{t^{-2},t}$ and $\Ad_{Z'}=\psi_{t^{-2},t^2}$. At roots of unity the normal elements $X_1^h$ and $X_2^n$ of Lemma~\ref{lem:extra-normal} are not of that form, and by Theorem~\ref{thm:main} the four elements together give $\Oz(A)$. For $rs=1$ the conjugations by $X_3$ and $Z'$ are trivial, and $\Oz(A)$ comes from $X_1^h$ alone (Corollary~\ref{cor:oneparameter}). In the one-parameter case $X_3$ and $Z'$ become the central elements $z$ and $z'$ of \cite{AD}, up to the scalars of Section~\ref{sec:presentation}.
\end{remark}

\section{The ozone group}\label{sec:ozone}

\subsection{Rigidity of center-fixing automorphisms}\label{sec:rigidity}

\begin{theorem}\label{thm:rigidity}
Every automorphism of $A$ fixing $Z(A)$ pointwise is diagonal, so $\Oz(A)\subseteq T\cap(\mu_\ell\times\mu_\ell)$.
\end{theorem}

\begin{proof}
Let $\varphi\in\Oz(A)$. Since $e_1^\ell$ and $e_2^\ell$ are central, $\varphi(e_1)^\ell=e_1^\ell$ and $\varphi(e_2)^\ell=e_2^\ell$. In a connected graded domain the top homogeneous component of a product is the product of the top components, so $\varphi(e_1)$ and $\varphi(e_2)$ have top degree one:
\begin{align*}
\varphi(e_1)=ae_1+be_2+c,\qquad \varphi(e_2)=de_1+fe_2+g .
\end{align*}
Modulo the ideal $(e_1)$ we have $A/(e_1)\cong\kk[e_2]$, and the first identity becomes $(b\bar e_2+c)^\ell=0$, so $b=c=0$. In the same way $A/(e_2)\cong\kk[e_1]$ gives $d=g=0$. Then $a^\ell=f^\ell=1$.
\end{proof}

A closely related statement follows from \cite[Theorem~4.1]{WY}. The elements $X_1,X_2,X_3,Z'$ generate a quantum affine space inside $A$ (Lemma~\ref{lem:torus}), their $\ell$th powers are central, and an automorphism of $A$ fixing those powers multiplies each of the four elements by an $\ell$th root of unity.

For $r,s$ transcendental over $\mathbb Q$ with $r^as^b=1$ only for $a=b=0$, every automorphism of $A$ is diagonal \cite[Theorem~3.9]{Tang11}. At roots of unity this fails. Proposition~\ref{prop:translations} gives non-diagonal automorphisms whenever $\gcd(n,N)\mid2$, and by Proposition~\ref{prop:graded} they cannot preserve the grading. Non-graded automorphisms at roots of unity also occur for PI quantum matrix algebras \cite{GL}. We do not determine $\Aut(A)$; the discriminant methods of \cite{CPWZ} might be the right tool.

\begin{proposition}\label{prop:graded}
Let $r,s\in\kk^\times$ with $r^2\neq s^2$. Every automorphism of $A$ that preserves the grading $\deg e_1=\deg e_2=1$ is diagonal.
\end{proposition}

\begin{proof}
Put $\sigma=r^2+s^2$ and $\rho=r^2s^2$, so that the cubic Serre relation is $f(e_1,e_2)=e_1^2e_2-\sigma e_1e_2e_1+\rho e_2e_1^2$ and $1-\sigma+\rho=(1-r^2)(1-s^2)$. The free algebra on $e_1,e_2$ has dimension $8$ in degree three, while $A_3$ has dimension $7$: its PBW basis is $X_1^3$, $X_1^2X_4$, $X_1X_4^2$, $X_4^3$, $X_1X_2$, $X_2X_4$, $X_3$. So the relations of degree three are the multiples of $f$.

Let $g$ be a graded automorphism, with $g(e_1)=ae_1+be_2$, $g(e_2)=ce_1+de_2$ and $ad-bc\neq0$. Then $f(g(e_1),g(e_2))=\lambda f$ in the free algebra for some $\lambda\in\kk$. The words $e_2^2e_1$ and $e_2^3$ do not occur in $f$, and their coefficients in $f(g(e_1),g(e_2))$ are
\begin{align*}
b\bigl(bc-(\sigma-\rho)ad\bigr)\qquad\text{and}\qquad b^2d\,(1-r^2)(1-s^2).
\end{align*}
If $b\neq0$, the first one gives $bc=(\sigma-\rho)ad$, hence $ad-bc=(1-r^2)(1-s^2)\,ad$. This is nonzero, so $d\neq0$ and $(1-r^2)(1-s^2)\neq0$, and the second coefficient is not zero. So $b=0$, and $a,d\neq0$. Composing with $\psi_{a,d}^{-1}$ we may assume $g(e_1)=e_1$ and $g(e_2)=e_2+\varepsilon e_1$, and we have to show $\varepsilon=0$.

Since $A$ is bigraded, every relation $u=0$ of bidegree $(i,j)$ gives, after applying $g$ and expanding in powers of $\varepsilon$, one relation in each bidegree $(i+k,j-k)$. For $u=f$ the part linear in $\varepsilon$ is $\varepsilon(1-\sigma+\rho)e_1^3$. As $A$ is a domain, $\varepsilon=0$ when $(1-r^2)(1-s^2)\neq0$.

Both Serre relations are symmetric in $r$ and $s$, so $U^+_{r,s}(B_2)$ and $U^+_{s,r}(B_2)$ are the same algebra with the same generators. For the remaining case we may then assume $r^2=1$ and $s^2\neq1$. Now $X_2=e_1e_2-e_2e_1$, so $g(X_2)=X_2$, and from $X_1X_2=s^2X_2X_1$,
\begin{align*}
g(X_3)=X_3+\varepsilon(X_1X_2-s^{-2}X_2X_1)=X_3+\varepsilon(s^2-s^{-2})X_2X_1 .
\end{align*}
Suppose $\varepsilon\neq0$ and apply $g$ to $X_3X_4=tX_4X_3$, with $g(X_4)=X_4+\varepsilon X_1$. The part linear in $\varepsilon$, divided by $\varepsilon$, gives
\begin{align*}
X_3X_1-tX_1X_3+(s^2-s^{-2})\bigl(X_2X_1X_4-tX_4X_2X_1\bigr)=0 .
\end{align*}
For $r^2=1$, \eqref{eq:pbw} reads $X_2X_1=s^{-2}X_1X_2$, $X_3X_1=t^{-2}X_1X_3$, $X_4X_1=X_1X_4-X_2$ and $X_4X_2=s^{-2}X_2X_4+X_3$. Hence
\begin{align*}
X_2X_1X_4&=s^{-2}X_1X_2X_4,\\
X_4X_2X_1&=s^{-4}X_1X_2X_4+s^{-2}X_1X_3-s^{-2}X_2^2,
\end{align*}
and the relation above becomes
\begin{align*}
(s^2-s^{-2})s^{-4}(s^2-t)\,X_1X_2X_4+\bigl(t^{-2}-t-(s^2-s^{-2})ts^{-2}\bigr)X_1X_3+(s^2-s^{-2})ts^{-2}\,X_2^2=0 .
\end{align*}
These are PBW monomials, so all three coefficients vanish. From the last one $s^4=1$, so $s^2=-1$ and $t^2=r^2s^2=-1$. Then the coefficient of $X_1X_3$ is $t^{-2}-t=-1-t$, which is not zero because $t^2\neq1$. This contradiction gives $\varepsilon=0$.
\end{proof}

\begin{proposition}\label{prop:translations}
Let $r,s$ be roots of unity with $r^2\neq s^2$, write $A=R[X_4;\tau,\partial]$ as in Section~\ref{sec:pbw}, and let $u=X_1^iX_2^jX_3^k$ with $i,j,k\geq0$.
\begin{enumerate}
\item $ua=\tau(a)u$ for every $a\in R$ if and only if
\begin{equation}\label{eq:transl}
r^2=t^{2k}s^{2j},\qquad s^{2(i+1)}=t^k,\qquad t^{2i+j+1}=1.
\end{equation}
\item If \eqref{eq:transl} holds, then for every $\lambda\in\kk$ there is an automorphism $\Phi_\lambda$ of $A$ with $\Phi_\lambda|_R=\mathrm{id}$ and $\Phi_\lambda(X_4)=X_4+\lambda u$. Moreover $\Phi_\lambda\Phi_\mu=\Phi_{\lambda+\mu}$, and for $\lambda\neq0$ the automorphism $\Phi_\lambda$ is not diagonal and does not lie in $\Oz(A)$.
\item A monomial $u$ satisfying \eqref{eq:transl} exists if and only if $\gcd(n,N)\mid2$.
\end{enumerate}
\end{proposition}

\begin{proof}
By \eqref{eq:pbw},
\begin{align*}
uX_1=t^{-2k}s^{-2j}X_1u,\qquad uX_2=t^{-k}s^{2i}X_2u,\qquad uX_3=t^{2i+j}X_3u,
\end{align*}
and comparing with $\tau$ gives (1). If \eqref{eq:transl} holds, then $(X_4+\lambda u)a=\tau(a)(X_4+\lambda u)+\partial(a)$ for all $a\in R$, so $\Phi_\lambda$ exists by the universal property of the Ore extension. Since $\Phi_\mu$ fixes $u$, $\Phi_\lambda\Phi_\mu=\Phi_{\lambda+\mu}$ and $\Phi_{-\lambda}$ is the inverse of $\Phi_\lambda$. For $\lambda\neq0$ the element $X_4+\lambda u$ is not a multiple of $X_4$, by the PBW basis, so $\Phi_\lambda$ is not diagonal, and $\Phi_\lambda\notin\Oz(A)$ by Theorem~\ref{thm:rigidity}.

For (3) put $I=i+1$ and $J=j+1$. Since $r^2=tp$ and $s^2=tp^{-1}$, \eqref{eq:transl} reads
\begin{align*}
p^J=t^{J+2k-2},\qquad p^I=t^{I-k},\qquad t^{2I+J-2}=1.
\end{align*}
The second identity gives $t^{2k}=t^{2I}p^{-2I}$, and with the first and the third we get $p^{2I+J}=1$. So $n\mid 2I+J$ and $N\mid 2I+J-2$, hence $\gcd(n,N)\mid2$. Conversely, if $\gcd(n,N)\mid2$, the Chinese remainder theorem gives $J\geq1$ with $J\equiv0\pmod n$ and $J\equiv2\pmod N$. Then $I=\ell$ and $k=0$ satisfy the three identities, and $u=X_1^{\ell-1}X_2^{J-1}$ is such a monomial.
\end{proof}

\begin{remark}\label{rem:translations}
Conjugation by $X_1,X_2,X_3$ is diagonal on the monomial basis of $R$. So if $0\neq v\in R$ and $va=\tau(a)v$ for all $a\in R$, every monomial in the support of $v$ satisfies \eqref{eq:transl}, and \eqref{eq:transl} describes all automorphisms that fix $R$ pointwise and send $X_4$ to $X_4+v$ with $v\in R$. For $(r,s)=(\zeta_8,\zeta_8^3)$ one can take $u=X_1^3X_2^3$, of degree nine. Here $t^2=1$, so $Z'$ is central, and \eqref{eq:Zexp} gives $\Phi_\lambda(Z')-Z'=\kappa\lambda X_1X_2u\neq0$ for $\lambda\neq0$, which shows directly that $\Phi_\lambda\notin\Oz(A)$. For $rs=1$ the monomial $u=X_1^{n-1}X_2^{n-1}$ works for every $q$ with $\ord(q^2)=n\geq3$.
\end{remark}

\subsection{Central weights}

Let $\zeta$ be a primitive $\ell$th root of unity and write $r=\zeta^a$ and $s=\zeta^b$, with $\gcd(\ell,a,b)=1$. Set $t_0=a+b$, so that $t=rs=\zeta^{t_0}$, and put
\begin{align*}
(Y_1,Y_2,Y_3,Y_4)=(X_1,X_2,X_3,Z').
\end{align*}
By the PBW relations \eqref{eq:pbw} and Lemma~\ref{lem:z-normal}, these elements satisfy
\begin{align*}
Y_iY_j=\zeta^{H_{ij}}Y_jY_i,
\end{align*}
where the exponents are read modulo $\ell$. With this convention the commutation matrix is
\begin{equation}\label{eq:H}
H=\begin{pmatrix}
0&2b&2t_0&2t_0\\
-2b&0&t_0&0\\
-2t_0&-t_0&0&-2t_0\\
-2t_0&0&2t_0&0
\end{pmatrix}.
\end{equation}
The bidegrees of $Y_1,Y_2,Y_3$ are $(1,0)$, $(1,1)$, $(1,2)$. Since $W$ has bidegree $(1,2)$, the element $Y_4=Z'=X_1W-s^4WX_1$ has bidegree $(2,2)$. Thus the degree matrix, with $\deg Y_i$ in its $i$th column, is
\begin{align*}
P=\begin{pmatrix}1&1&1&2\\0&1&2&2\end{pmatrix}.
\end{align*}
For a column vector $m=(m_1,m_2,m_3,m_4)^T$ and the ordered monomial $Y^m=Y_1^{m_1}Y_2^{m_2}Y_3^{m_3}Y_4^{m_4}$ we have
\begin{align*}
Y_iY^m=\zeta^{(Hm)_i}\,Y^mY_i,\qquad \deg(Y^m)=Pm.
\end{align*}

\begin{lemma}\label{lem:torus}
The $Y_i$ generate a quantum affine space inside $A$, and the Laurent monomials $Y^m$, $m\in\ZZ^4$, span the torus $\mathcal T$.
\end{lemma}

\begin{proof}
By Lemma~\ref{lem:z-normal}, $X_4'=\kappa^{-1}X_2^{-1}X_1^{-1}Z'$, so the change from $(X_1,X_2,X_3,X_4')$ to $(Y_1,\dots,Y_4)$ is unimodular and both sets of Laurent monomials span $\mathcal T$. Linear independence of the ordered monomials in the $Y_i$ also follows from the PBW basis: the term of highest $X_4$-degree of $Y_1^iY_2^jY_3^cY_4^m$ is a nonzero multiple of $X_1^{i+m}X_2^{j+m}X_3^cX_4^m$, by \eqref{eq:Zexp}.
\end{proof}

Let $\mathcal K_H=\{m\in\ZZ^4:\ Hm\equiv0\pmod\ell\}$, the lattice of central Laurent monomials of $\mathcal T$, and let $L_Z\subseteq\ZZ^2$ be the group generated by the bidegrees of nonzero bihomogeneous central elements of $A$.

\begin{lemma}\label{lem:lattice}
$L_Z=P\mathcal K_H$. Hence, for $g=(u,v)\in(\ZZ/\ell)^2$,
\begin{align*}
\psi_{\zeta^u,\zeta^v}\in\Oz(A)\iff P^Tg\in\operatorname{im}(H\bmod\ell).
\end{align*}
\end{lemma}

\begin{proof}
A central element of $A$ commutes with $Q(A)=Q(\mathcal T)$, so in the monomial basis of $\mathcal T$ all its exponents lie in $\mathcal K_H$; its bidegree is then in $P\mathcal K_H$. Conversely, for $m\in\mathcal K_H$ choose $\mathbf b\in\ZZ_{\geq0}^4$ with $m+\ell\mathbf b\geq0$. Then $Y^{m+\ell\mathbf b}$ and the $Y_i^\ell$ are nonzero central elements of $A$, and $Pm=P(m+\ell\mathbf b)-\sum_ib_iP(\ell e_i)$ lies in $L_Z$.

The center is bigraded, since the torus $T$ acts on it. So $\psi_{\zeta^u,\zeta^v}$ fixes $Z(A)$ exactly when $g$ annihilates $L_Z=P\mathcal K_H$, that is, when $P^Tg\in(\ker H\bmod\ell)^\perp$. For the dot product on $(\ZZ/\ell)^4$, $(\ker H)^\perp=\operatorname{im}H^T=\operatorname{im}H$, because $H$ is antisymmetric and the pairing is perfect.
\end{proof}

\begin{theorem}\label{thm:main}
$\Oz(A)=\bigl\langle\Ad_{X_3},\ \Ad_{Z'},\ \Ad_{X_1^h},\ \Ad_{X_2^n}\bigr\rangle$.
\end{theorem}

\begin{proof}
By Theorem~\ref{thm:rigidity} an ozone automorphism is some $\psi_{\zeta^u,\zeta^v}$, and by Lemma~\ref{lem:lattice} there is $m\in(\ZZ/\ell)^4$ with $Hm=P^T(u,v)^T$, that is,
\begin{align*}
2bm_2+2t_0(m_3+m_4)&=u, & -2bm_1+t_0m_3&=u+v,\\
-2t_0m_1-t_0m_2-2t_0m_4&=u+2v, & -2t_0m_1+2t_0m_3&=2u+2v .
\end{align*}
The fourth equation minus twice the second gives $2(a-b)m_1\equiv0$. The third, minus twice the second, plus the first, gives $(a-b)(2m_1+m_2)\equiv0$, hence $(a-b)m_2\equiv0$. Since $h$ and $n$ are the additive orders of $2(a-b)$ and $a-b$ modulo $\ell$, $m_1\in h\ZZ$ and $m_2\in n\ZZ$. So $m$ is a combination of $he_1$, $ne_2$, $e_3$, $e_4$, and
\begin{align*}
H(he_1)&=P^T(0,-2bh)^T, & H(ne_2)&=P^T(2bn,-2bn)^T,\\
He_3&=P^T(2t_0,-t_0)^T, & He_4&=P^T(2t_0,-2t_0)^T,
\end{align*}
where the first two use $2(a-b)h\equiv0$ and $(a-b)n\equiv0$. As $P^T$ is injective, $(u,v)$ is the same combination of these four vectors. Up to sign they are the exponents of $\Ad_{X_1^h}$, $\Ad_{X_2^n}$, $\Ad_{X_3}$ and $\Ad_{Z'}$ (Lemmas~\ref{lem:z-normal} and~\ref{lem:extra-normal}), and conjugation by a normal element fixes the center.
\end{proof}

In particular every $m\in\mathcal K_H$ has $h\mid m_1$ and $n\mid m_2$. Let
\begin{align*}
V=\{m\in\ZZ^4:\ h\mid m_1,\ n\mid m_2\}.
\end{align*}
Then $\mathcal K_H\subseteq V$, every $Y^m$ with $m\in V$ normalizes $A$, and $m\mapsto\Ad_{Y^m}$ induces $V/\mathcal K_H\cong\Oz(A)$.

\begin{corollary}\label{cor:closed}
For $\psi=\psi_{\alpha,\beta}\in T$ put $\xi=\alpha\beta$ and $\eta=\alpha\beta^2$, the scalars by which $\psi$ multiplies $X_2$ and $X_3$. Then $\psi\mapsto(\xi,\eta)$ is an isomorphism $T\to(\kk^\times)^2$ and
\begin{align*}
\Oz(A)\cong\langle t,p^h\rangle\times\langle t^\delta\rangle,\qquad (\PIdeg A)^2=hn\,|\Oz(A)| .
\end{align*}
Here $p^h=1$ if $n$ is odd and $p^h=-1$ if $n$ is even.
\end{corollary}

\begin{proof}
The inverse map is $\alpha=\xi^2\eta^{-1}$, $\beta=\eta\xi^{-1}$. The four generators of Theorem~\ref{thm:main} go to
\begin{align*}
(t^{-1},1),\qquad (1,t^2),\qquad (r^{2h},r^{4h}),\qquad (1,s^{2n}).
\end{align*}
Since $r^2=tp$ and $p^{2h}=1$, $(r^{2h},r^{4h})=(t^hp^h,t^{2h})$, which is $(p^h,1)$ times a product of powers of the first two. Since $s^2=tp^{-1}$, $s^{2n}=t^n$. So the image is $\langle t,p^h\rangle\times\langle t^2,t^n\rangle$, and $\langle t^2,t^n\rangle=\langle t^\delta\rangle$.

For the PI degree, $[\ZZ^4:\mathcal K_H]=(\PIdeg A)^2$ because $\mathcal T$ is a PI quantum torus with $Q(\mathcal T)=Q(A)$ (Section~\ref{sec:pbw}), so both have the PI degree of $Q(A)$ \cite[Theorem~13.6.5]{MR}, and for $\mathcal T$ it is given by \cite[Proposition~7.1]{DP93}. Then $(\PIdeg A)^2=[\ZZ^4:V]\,[V:\mathcal K_H]=hn\,|\Oz(A)|$.
\end{proof}

In \cite[Theorem~3.2]{MP} the PI degree is given by cases on the $2$-adic valuations of $\ord r$ and $\ord s$, and it is computed from the quantum affine space on $X_1,\dots,X_4$ attached to the Ore presentation \cite[Section~3.2]{MP}. Corollary~\ref{cor:closed} gets the same value from the torus $\mathcal T$ and the ozone group.

\begin{corollary}\label{cor:oneparameter} Let $q$ be a root of unity with $q^4\neq1$, and put $r=q$ and $s=q^{-1}$, so that $t=1$,
$p=q^2$ and $n=\ord(q^2)\ge3$. Then $\Oz(U_q^+(B_2))\cong\mu_{\gcd(2,n)}$, generated by
$\mathrm{Ad}_{X_1^h}=\psi_{1,p^h}$.
\end{corollary}

\begin{proof}
Here $t=1$ and $p=q^2$, so Corollary~\ref{cor:closed} gives $\langle p^h\rangle$.
\end{proof}

For $\ord q\geq5$ this is \cite{GV-Uq}; the case $\ord q=3$, excluded there, is included here.

\begin{remark}\label{rem:generic-one}
When $q$ is not a root of unity the same group appears for a different reason. By \cite[Lemma~3.1]{AD}, $Z(U_q^+(B_2))=\kk[z,z']$ with $z=x_3$ of degree $(1,2)$ and $z'$ of degree $(2,2)$. An automorphism fixing the center fixes $z$, so it stabilizes $(z)$ and is diagonal \cite[Proposition~3.3]{AD}; this also follows from \cite{Lau07}. Then $\psi_{\alpha,\beta}$ fixes $z$ and $z'$ exactly when $\alpha\beta^2=\alpha^2\beta^2=1$, that is, $\alpha=1$ and $\beta^2=1$. So the automorphisms fixing the center form $\{\mathrm{id},\psi_{1,-1}\}$. At a root of unity the center also contains $x_4^n=e_2^n$, and $\psi_{1,-1}(e_2^n)=(-1)^ne_2^n$, so $\psi_{1,-1}$ survives in $\Oz(U_q^+(B_2))$ exactly when $n$ is even, as in Corollary~\ref{cor:oneparameter}.
\end{remark}

\subsection{The fixed ring of the ozone group}

The ozone group acts diagonally on the PBW basis:
\begin{align*}
\psi_{\alpha,\beta}(X_1^iX_2^jX_3^cX_4^m)=\alpha^{i+j+c}\beta^{j+2c+m}X_1^iX_2^jX_3^cX_4^m .
\end{align*}
So $A^{\Oz(A)}$ is spanned by the PBW monomials whose weight is killed by the four generators of Theorem~\ref{thm:main}. It always contains $Z(A)$, and the inclusion is always strict.

\begin{theorem}\label{thm:strict}
$Z(A)\subsetneq A^{\Oz(A)}$.
\end{theorem}

\begin{proof}
The commutation pairing $(m,m')\mapsto\zeta^{m^THm'}$ is perfect on the finite group $\ZZ^4/\mathcal K_H$. Let $V^\perp=\{m:\ m^THm'\equiv0\pmod\ell\ \text{for all }m'\in V\}$. Then $\mathcal K_H\subseteq V^\perp$ and $[V^\perp:\mathcal K_H]=[\ZZ^4:V]=hn\geq2$, so there is $m\in V^\perp\setminus\mathcal K_H$. Take $\mathbf b\in\ZZ^4_{\geq0}$ with $m+\ell\mathbf b\geq0$ and put $f=Y^{m+\ell\mathbf b}$, a nonzero element of $A$. Every ozone automorphism is $\Ad_{Y^{m'}}$ with $m'\in V$, and it fixes $f$ because $m'^TH(m+\ell\mathbf b)\equiv0$. But $m+\ell\mathbf b\notin\mathcal K_H$, so $f$ does not commute with all the $Y_i$, and it is not central.
\end{proof}

In $\mathcal T$, the fixed ring of the ozone group is spanned by the $Y^m$ with $m\in V^\perp$, a lattice that contains $\mathcal K_H$ with index $hn=(\PIdeg A)^2/|\Oz(A)|$. This agrees with the general theory: $A$ is a noetherian PI algebra, AS-regular by Proposition~\ref{prop:regularity}, so \cite[Proposition~3.9(1),(2)]{CGWZ25} gives
\begin{align*}
\operatorname{rk}_{Z(A)}A^{\Oz(A)}=\frac{\operatorname{rk}_{Z(A)}A}{|\Oz(A)|}=hn>1,
\end{align*}
which already implies Theorem~\ref{thm:strict}. The lattice $V^\perp$ gives more, namely explicit noncentral invariants.

\section{Homological determinant, invariant rings and the Nakayama automorphism}\label{sec:homological}

\subsection{Homological properties}\label{sec:trace}

\begin{proposition}\label{prop:regularity}
For any $r,s\in\kk^\times$ with $r^2\neq s^2$, $A$ is a noetherian connected graded AS-regular domain of global dimension four and AS index seven.
\end{proposition}

\begin{proof}
$A=\kk[X_1][X_2;\tau_2][X_3;\tau_3][X_4;\tau,\partial]$ is an iterated Ore extension with diagonal automorphisms, graded by $\deg(X_1,X_2,X_3,X_4)=(1,2,3,1)$; $\partial$ is homogeneous of degree one since $\partial(X_1)\in\kk X_2$ and $\partial(X_2)\in\kk X_3$. By \cite[Theorem~3.3]{LWW} each step preserves the twisted Calabi--Yau property and raises the dimension by one, and for connected graded algebras twisted Calabi--Yau is the same as AS-regular \cite[\S1.2]{LWW}. So $A$ is AS-regular of global dimension four. Its Hilbert series is $H_A(z)=((1-z)^2(1-z^2)(1-z^3))^{-1}$, with $H_A(z^{-1})=z^7H_A(z)$, so the AS index is $7$ \cite{JZ}.
\end{proof}

\begin{proposition}\label{prop:centergeometry}
Let $r,s$ be roots of unity with $r^2\neq s^2$. Then $A$ is Auslander-regular, Cohen--Macaulay and homologically homogeneous of dimension four, and $Z(A)$ is an affine normal Cohen--Macaulay domain of Krull dimension four with rational singularities.
\end{proposition}

\begin{proof}
$A$ is a noetherian connected graded PI algebra of finite global dimension, so it is Auslander-regular and Cohen--Macaulay \cite{SZ}. Every simple module $S$ is finite dimensional, since $A$ is finite over its affine center, so the Cohen--Macaulay property gives $j_A(S)=4$; as the global dimension is four, every simple module has projective dimension four, and $A$ is homologically homogeneous. Then $Z(A)$ is normal and Cohen--Macaulay \cite[Theorem~2.2(3)]{SVdB} with rational singularities \cite[Theorem~1.1]{SVdB}. Its dimension is four because $A$ is finite over it.
\end{proof}

For a finite group $G\subseteq T$ and $g=\psi_{\alpha,\beta}$, put $\chi_1(g)=\alpha$, $\chi_2(g)=\alpha\beta$, $\chi_3(g)=\alpha\beta^2$, $\chi_4(g)=\beta$, the eigenvalues on $X_1,\dots,X_4$, and $w=(1,2,3,1)$.

\begin{lemma}\label{lem:molien}
For $g\in G$ and a character $\theta$ of $G$, with $A_\theta=\{x\in A:\ g(x)=\theta(g)x\ \text{for all }g\}$,
\begin{align*}
\Tr_A(g,z)&=\prod_{i=1}^4(1-\chi_i(g)z^{w_i})^{-1},\qquad
H_{A_\theta}(z)=\frac1{|G|}\sum_{g\in G}\theta(g)^{-1}\Tr_A(g,z),\\
\Tr_A(g,z^{-1})&=z^7(\alpha^3\beta^4)^{-1}\Tr_A(g^{-1},z).
\end{align*}
\end{lemma}

\begin{proof}
Each PBW monomial is an eigenvector of weight $\alpha^{i+j+c}\beta^{j+2c+m}$ and degree $i+2j+3c+m$; summing gives the trace. The idempotent $|G|^{-1}\sum_g\theta(g)^{-1}g$ projects onto $A_\theta$. The last identity comes from $(1-\chi z^{-w})^{-1}=-\chi^{-1}z^w(1-\chi^{-1}z^w)^{-1}$ applied to the four factors, using $\chi_1\chi_2\chi_3\chi_4=\alpha^3\beta^4$.
\end{proof}

\begin{lemma}\label{lem:noqr}
For $g\neq1$ in $T$, at most two of $\chi_1(g),\dots,\chi_4(g)$ equal $1$. So $\Tr_A(g,z)$ has a pole of order at most two at $z=1$, and no nontrivial element of $T$ is a quasi-reflection.
\end{lemma}

\begin{proof}
Any three of $\alpha,\alpha\beta,\alpha\beta^2,\beta$ equal to $1$ force $\alpha=\beta=1$.
\end{proof}

\begin{proposition}\label{prop:hdet}
$\hdet(\psi_{\alpha,\beta})=\alpha^3\beta^4$.
\end{proposition}

\begin{proof}
At $z=\infty$ the trace is $(\alpha^3\beta^4)^{-1}z^{-7}+\cdots$, and the coefficient of $z^{-7}$ is $\hdet(g)^{-1}$ by \cite[Lemma~2.6]{JZ}, with the sign $(-1)^4$ and the AS index $7$ of Proposition~\ref{prop:regularity}. The lemma needs $g$ to be rational over $\kk$, which holds for every graded automorphism of an AS-regular algebra \cite[Proposition~4.2]{JZ}.
\end{proof}

\subsection{AS-Gorenstein invariant rings}\label{sec:gorenstein}

\begin{lemma}\label{lem:stanley}
Let $G\subseteq T$ be finite and $B=A^G$. Then $B$ is a noetherian connected graded AS-Cohen--Macaulay PI domain, and $B$ is AS-Gorenstein if and only if $H_B(z^{-1})=\pm z^mH_B(z)$ for some $m\in\ZZ$.
\end{lemma}

\begin{proof}
$A$ is a noetherian AS-regular PI algebra, so this is \cite[Proposition~3.8]{KKZ-Hopf}. In more detail, $B$ is a noetherian domain \cite[Lemma~2.4(b)]{KKZ-Hopf} and AS-Cohen--Macaulay \cite[Lemma~3.2(b)]{KKZ-Hopf}, \cite[Lemma~3.1(1)]{JZ}; it is PI, so it has enough normal elements, and the noncommutative Stanley theorem \cite[Theorem~6.2]{JZ} gives the equivalence.
\end{proof}

\begin{theorem}\label{thm:gorenstein}
For a finite group $G\subseteq T$ the following are equivalent:
\begin{enumerate}
\item $A^G$ is AS-Gorenstein;
\item $\hdet$ is trivial on $G$;
\item $\alpha^3\beta^4=1$ for every $\psi_{\alpha,\beta}\in G$.
\end{enumerate}
In that case $A^G$ has AS index $7$.
\end{theorem}

\begin{proof}
(2)$\Leftrightarrow$(3) is Proposition~\ref{prop:hdet}, and (2)$\Rightarrow$(1) is \cite[Theorem~3.3]{JZ}. Since $G$ contains no quasi-reflection (Lemma~\ref{lem:noqr}), (1)$\Rightarrow$(2) is a case of \cite[Corollary~4.11]{KKZ-Hopf}. For completeness we write the argument of \cite[Lemma~4.9 and Theorem~4.10]{KKZ-Hopf} with the Molien series of $A$, since it also gives the AS index. For (1)$\Rightarrow$(3), let $B=A^G$ and $\theta(g)=\alpha^3\beta^4$. By Lemma~\ref{lem:stanley}, $H_B(z^{-1})=\pm z^mH_B(z)$. Averaging the last identity of Lemma~\ref{lem:molien} over $G$ gives
\begin{equation}\label{eq:recipB}
H_B(z^{-1})=z^7H_{A_{\theta^{-1}}}(z).
\end{equation}
In the two Molien sums for $H_B$ and $H_{A_{\theta^{-1}}}$ the identity contributes the same term $|G|^{-1}H_A(z)$, with a pole of order four at $z=1$, and by Lemma~\ref{lem:noqr} every other term has a pole of order at most two. So $H_{A_{\theta^{-1}}}-H_B$ has a pole of order at most two, and by \eqref{eq:recipB} so does $(\pm z^m-z^7)H_B(z)$. Since $H_B$ has a pole of order four, $\pm z^m-z^7$ vanishes to order two at $z=1$, which forces the sign $+$ and $m=7$. Then $H_B=H_{A_{\theta^{-1}}}$, and comparing constant terms, $1$ against $0$ unless $\theta=1$, gives $\theta=1$.
\end{proof}

\begin{corollary}\label{cor:cyclic}
The finite subgroups $G\subseteq T$ with $A^G$ AS-Gorenstein are exactly $G=\{\psi_{\gamma^4,\gamma^{-3}}:\ \gamma\in\mu_d\}$, $d\geq1$. They are cyclic.
\end{corollary}

\begin{proof}
$\gamma\mapsto(\gamma^4,\gamma^{-3})$ is an isomorphism from $\kk^\times$ onto the kernel of $(\alpha,\beta)\mapsto\alpha^3\beta^4$, with inverse $(\alpha,\beta)\mapsto\alpha\beta$.
\end{proof}

In the coordinates $(\xi,\eta)$ of Corollary~\ref{cor:closed}, $\alpha^3\beta^4=(\alpha\beta)^2\alpha\beta^2=\xi^2\eta$.

\begin{corollary}\label{cor:ozgorenstein}
$A^{\Oz(A)}$ is AS-Gorenstein if and only if $t^\delta=1$, that is, $rs=1$, or $rs=-1$ and $n$ is even. More precisely, $\hdet(\Oz(A))=\langle t^\delta\rangle$, and the largest subgroup of $\Oz(A)$ with AS-Gorenstein fixed ring is
\begin{align*}
\Gor=\{(\xi,\xi^{-2}):\ \xi\in\langle t,p^h\rangle\}\cong\langle t,p^h\rangle,
\end{align*}
which is cyclic, of index $\ord(t^\delta)$ in $\Oz(A)$.
\end{corollary}

\begin{proof}
On $\Oz(A)=\langle t,p^h\rangle\times\langle t^\delta\rangle$ the homological determinant is $(\xi,\eta)\mapsto\xi^2\eta$. Its image is $\langle t^2,t^\delta\rangle=\langle t^\delta\rangle$, because $p^{2h}=1$, and its kernel is $\Gor$; note $\xi^{-2}\in\langle t^2\rangle\subseteq\langle t^\delta\rangle$. By Theorem~\ref{thm:gorenstein} a subgroup has AS-Gorenstein fixed ring exactly when it lies in $\Gor$, and $\Gor$ is cyclic by Corollary~\ref{cor:cyclic}.
\end{proof}

\begin{corollary}\label{cor:fixedregular}
$A^{\Oz(A)}$ is AS-regular if and only if $\Oz(A)$ is trivial, if and only if $rs=1$ and $n$ is odd. If $t^\delta=1$ and $\Oz(A)$ is not trivial, then $\Oz(A)=\langle\psi_{1,-1}\rangle$ and
\begin{align*}
H_{A^{\Oz(A)}}(z)=\frac{1+z^3}{(1-z)(1-z^2)(1-z^3)(1-z^4)} .
\end{align*}
\end{corollary}

\begin{proof}
An AS-regular fixed ring is AS-Gorenstein, so $t^\delta=1$ by Corollary~\ref{cor:ozgorenstein}. Then $t=\pm1$, $p^h=\pm1$ and $\langle t^\delta\rangle=1$, so every element of $\Oz(A)$ has $(\xi,\eta)=(\pm1,1)$; the nontrivial one is $(\alpha,\beta)=(1,-1)$. Averaging the traces of the identity and of $\psi_{1,-1}$ gives the displayed series. Its reciprocal is not a polynomial, since it has a pole at a primitive sixth root of unity, while a finite graded free resolution of the trivial module would make it one. So the fixed ring has infinite global dimension. Finally $\Oz(A)=\langle t,p^h\rangle\times\langle t^\delta\rangle$ is trivial exactly when $t=1$ and $p^h=1$, that is, $rs=1$ and $n$ odd.
\end{proof}

\begin{proposition}\label{prop:numerator}
Let $d$ be a multiple of the exponent of $G\subseteq T$ and
$\mathcal R_G=\{v\in\{0,\dots,d-1\}^4:\ \prod_i\chi_i(g)^{v_i}=1\ \text{for all }g\in G\}$. Then
\begin{align*}
H_{A^G}(z)=\frac{\sum_{v\in\mathcal R_G}z^{w\cdot v}}{(1-z^d)^2(1-z^{2d})(1-z^{3d})}.
\end{align*}
If $\alpha^3\beta^4=1$ on $G$, the numerator $P_G$ satisfies $z^{7(d-1)}P_G(z^{-1})=P_G(z)$.
\end{proposition}

\begin{proof}
Write each PBW exponent as $v+d\mathbf b$ with $0\leq v_i<d$; the character depends only on $v$, and $\mathbf b$ gives four geometric series. For the symmetry use $v\mapsto(d-1)(1,1,1,1)-v$, whose effect on the character is multiplication by $(\alpha^3\beta^4)^{d-1}$.
\end{proof}

\subsection{The Nakayama automorphism}\label{sec:CY}

In this subsection $r,s\in\kk^\times$ are arbitrary with $r^2\neq s^2$; Lemmas~\ref{lem:model} and~\ref{lem:z-normal} hold with the same proofs, since they never use that $r,s$ are roots of unity. The units of the connected graded domain $A$ are scalars, so $A$ has a unique Nakayama automorphism $\mu_A$.

Write the relations \eqref{eq:pbw} as $X_kX_j=\lambda_{kj}X_jX_k+\delta_k(X_j)$ for $j<k$. Then
\begin{align*}
\lambda_{21}&=s^{-2}, & \lambda_{31}&=t^{-2}, & \lambda_{32}&=t^{-1}, & \lambda_{41}&=r^{-2}, & \lambda_{42}&=s^{-2}, & \lambda_{43}&=t^{-1},
\end{align*}
and the only nonzero values of the $\delta_k$ on the $X_j$ are $\delta_4(X_1)=-r^{-2}X_2$ and $\delta_4(X_2)=X_3$. Put $\lambda_{jk}=\lambda_{kj}^{-1}$ and $\lambda_{kk}=1$. So $A$ is a diagonalized iterated Ore extension in the sense of Goodearl and Yakimov \cite[Definition~3.4]{GY}, and since $\delta_k(X_j)$ lies in the subalgebra generated by $X_{j+1},\dots,X_{k-1}$, it is reversible \cite[Lemma~3.5]{GY}. The reversed presentation is
\begin{align*}
A=\kk[X_4][X_3;\sigma_3'][X_2;\sigma_2',\partial_2'][X_1;\sigma_1,\partial_1],
\end{align*}
with $\partial_2'(X_4)=-s^2X_3$ and $\partial_1(X_4)=X_2$. Goodearl and Yakimov compute the Nakayama automorphism of such an algebra by applying the theorem of Liu, Wang and Wu \cite[Theorem~3.3]{LWW} to both presentations \cite[Theorem~3.6]{GY}:
\begin{align}\label{eq:GY}
\mu_A(X_k)=\Big(\prod_{j=1}^4\lambda_{kj}\Big)X_k .
\end{align}
For $U_q^+(B_2)$ the same two presentations were used in \cite[Theorem~4.14]{GV-Uq}, following a suggestion of Xin Tang.

\begin{theorem}\label{thm:nakayama}
The Nakayama automorphism of $A=U^+_{r,s}(B_2)$ is
\begin{align*}
\mu_A=\psi_{t^4,t^{-3}}=\Ad_{(X_3Z')^{-1}} .
\end{align*}
In particular $A$ is Calabi--Yau if and only if $rs=1$.
\end{theorem}

\begin{proof}
By \eqref{eq:GY},
\begin{align*}
\mu_A(X_1)&=\lambda_{12}\lambda_{13}\lambda_{14}X_1=s^2t^2r^2X_1=t^4X_1,\\
\mu_A(X_2)&=\lambda_{21}\lambda_{23}\lambda_{24}X_2=s^{-2}t\,s^2X_2=tX_2,\\
\mu_A(X_3)&=\lambda_{31}\lambda_{32}\lambda_{34}X_3=t^{-2}t^{-1}t\,X_3=t^{-2}X_3,\\
\mu_A(X_4)&=\lambda_{41}\lambda_{42}\lambda_{43}X_4=r^{-2}s^{-2}t^{-1}X_4=t^{-3}X_4 .
\end{align*}
Since $e_1=X_1$ and $e_2=X_4$, $\mu_A=\psi_{t^4,t^{-3}}$; the values on $X_2$ and $X_3$ are $\alpha\beta$ and $\alpha\beta^2$ for $(\alpha,\beta)=(t^4,t^{-3})$, as they must be. By Lemma~\ref{lem:z-normal}, $\Ad_{X_3}\Ad_{Z'}=\Ad_{X_3Z'}$ multiplies $e_1$ by $t^{-4}$ and $e_2$ by $t^3$, so it is $\mu_A^{-1}$. Finally $\psi_{t^4,t^{-3}}=\mathrm{id}$ exactly when $t^4=t^3=1$, that is, $t=1$.
\end{proof}

Note that $\hdet(\mu_A)=t^{12}t^{-12}=1$, and that for $rs=1$ Theorem~\ref{thm:nakayama} is \cite[Theorem~4.14]{GV-Uq}.

\begin{corollary}\label{cor:nakoz}
Let $r,s$ be roots of unity with $r^2\neq s^2$. Then $\mu_A\in\Oz(A)$; in the coordinates of Corollary~\ref{cor:closed} it is $(\xi,\eta)=(t,t^{-2})$, an element of $\Gor$. Moreover:
\begin{enumerate}
\item if $rs=1$, $A$ is Calabi--Yau, $A^{\Oz(A)}$ is AS-Gorenstein and $Z(A)$ is Gorenstein;
\item if $rs=-1$ and $n$ is even, $\Oz(A)$ acts with trivial homological determinant and $A^{\Oz(A)}$ is AS-Gorenstein, but $A$ is not Calabi--Yau;
\item in all remaining cases, $A$ is not Calabi--Yau and $A^{\Oz(A)}$ is not AS-Gorenstein.
\end{enumerate}
\end{corollary}

\begin{proof}
$\mu_A$ is a product of conjugations by normal elements, so it fixes the center, and $(\xi,\eta)=(t^4t^{-3},t^4t^{-6})=(t,t^{-2})$. The three cases come from Theorem~\ref{thm:nakayama} and Corollary~\ref{cor:ozgorenstein}. In case (1) the center is Gorenstein because $A$ is a noetherian PI Calabi--Yau algebra \cite[Theorem~1.11, (3)$\Rightarrow$(4)]{CGWZ25}, as in \cite[Corollary~4.16]{GV-Uq} for $\ord q\geq5$; this also follows from Theorem~\ref{thm:center-Gorenstein} with $N=1$.
\end{proof}

For instance, if $r=\zeta_8$ and $s=\zeta_8^3$ we are in case (2), and $\Oz(A)\cong\mu_2$ is generated by $\mu_A=\psi_{1,-1}$. By \cite[Theorem~3.8]{LWZ}, if $A$ is Calabi--Yau then $\hdet$ is trivial on $\Oz(A)$. Case (2) shows that the converse fails here, as it does for the down-up algebra $A(0,1)$ \cite[Example~3.9]{LWZ} and for the two-parameter Heisenberg algebras \cite[Corollary~6.2]{GV-Hpq}.

\section{The center}\label{sec:fullcenter}

\subsection{The cocycle twist}\label{sec:twists}

Choose $q\in\kk^\times$ with $q^2=p$, and let $A_0=U^+_{q,q^{-1}}(B_2)$, with PBW generators written in lower case $x_1,x_2,x_3,x_4$. So $x_1x_4=q^2x_4x_1+x_2$, $x_4x_2=px_2x_4+x_3$, and $x_3$ is central in $A_0$ by Lemma~\ref{lem:z-normal} with $t=1$. Since $p^2\neq1$, $q^4\neq1$.

\begin{proposition}\label{prop:twist}
For $m,m'\in\ZZ^2$ put $c(m,m')=t^{m_1m_2'}$, and let $A_0^c$ be $A_0$ with the product $x*x'=c(\deg x,\deg x')xx'$ on bihomogeneous elements. Then $X_1\mapsto x_1$, $X_4\mapsto x_4$ extends to an isomorphism of bigraded algebras $\iota:A\to A_0^c$, with $\iota(X_2)=tx_2$ and $\iota(X_3)=tx_3$.
\end{proposition}

\begin{proof}
Under the twisted product the words $x_1^2x_4$, $x_1x_4x_1$, $x_4x_1^2$ acquire the factors $t^2,t,1$, and $x_1x_4^3$, $x_4x_1x_4^2$, $x_4^2x_1x_4$, $x_4^3x_1$ acquire $t^3,t^2,t,1$. Since $r^2=tq^2$, $s^2=tq^{-2}$ and $rs=t$, the relations \eqref{eq:serre} of $A$, written in $x_1,x_4$ with the product $*$, become $t^2$ and $t^3$ times the corresponding relations of $A_0$, so $\iota$ is a surjective bigraded homomorphism. Both algebras have the PBW Hilbert series, so $\iota$ is an isomorphism. Finally $x_1*x_4-r^2x_4*x_1=t(x_1x_4-q^2x_4x_1)=tx_2$, and in the same way $\iota(X_3)=x_4*(tx_2)-s^{-2}(tx_2)*x_4=t(x_4x_2-q^2x_2x_4)=tx_3$.
\end{proof}

Up to normalization, this is the cocycle deformation of Hu and Pei \cite{HP1,HP2}. On PBW monomials,
\begin{align*}
\iota(X_1^iX_2^jX_3^cX_4^m)=t^{\Phi}x_1^ix_2^jx_3^cx_4^m,\qquad \Phi=j+c+\tbinom j2+2\tbinom c2+i(j+2c+m)+j(2c+m)+cm .
\end{align*}
A homogeneous central element of $A_0$ of degree $(a,b)$ satisfies $z*x_1=t^{-b}x_1*z$ and $z*x_4=t^{a}x_4*z$, so the twist does not preserve the center, and the ozone groups of $A$ and $A_0$ are in general different. For $(r,s)=(\zeta_{12},\zeta_{12}^3)$ one has $\Oz(A_0)\cong\mu_2$ with AS-Gorenstein fixed ring, while $\Oz(A)\cong\mu_6\times\mu_3$ and $A^{\Oz(A)}$ is not AS-Gorenstein.

\subsection{A presentation of the center}\label{sec:presentation}

The center of $A_0$ is generated by five elements \cite[Theorem~9.2]{BM}. To reach $Z(A)$ we need more of $A_0$ than its center: by Proposition~\ref{prop:twist}, a nonzero bihomogeneous central element of $A$ corresponds to a normal element of $A_0$. In $A_0$ put
\begin{align*}
W_0=x_3+(p-1)x_2x_4,\qquad
C=\frac{x_1W_0-p^{-2}W_0x_1}{1-p^{-2}},\qquad
\eta_0=\frac{p}{p+1},\quad \gamma_1=(1-p)^n,\quad\gamma_2=\eta_0^{\,h},
\end{align*}
and $\omega=p^h\in\{1,-1\}$. In the notation of Andruskiewitsch and Dumas \cite[Sections~3.1.2 and~3.1.4]{AD}, $x_2=e_3$, $x_3=z$, $W_0=w$ and $(1-p^{-2})C=z'$. Under the isomorphism $\iota$ of Proposition~\ref{prop:twist} the two-parameter elements of Section~\ref{sec:normal} go to these:
\begin{align*}
\iota(X_3)=t\,x_3,\qquad \iota(W)=t\,W_0,\qquad \iota(Z')=t^3(1-p^{-2})\,C .
\end{align*}
Indeed $\iota(X_2X_4)=t^2x_2x_4$ and $t^2(s^{-2}-t^{-1})=t(p-1)$, which gives $\iota(W)$. Since $W_0$ has bidegree $(1,2)$, $x_1*W_0=t^2x_1W_0$ and $W_0*x_1=W_0x_1$, so $\iota(Z')=t\bigl(t^2x_1W_0-s^4W_0x_1\bigr)=t^3(x_1W_0-p^{-2}W_0x_1)$, because $s^4t^{-2}=p^{-2}$. Thus, up to nonzero scalars, the twist sends Tang's elements to those of Andruskiewitsch and Dumas.

\begin{lemma}\label{lem:normal-center-model}
The elements
\begin{align*}
E=x_1^h,\quad F=W_0^h,\quad U=x_2^n,\quad V=x_4^n,\quad x_3,\quad C
\end{align*}
generate a commutative subalgebra $\mathcal S\subseteq A_0$ with presentation
\begin{equation}\label{eq:normal-CI}
\mathcal S\cong\frac{\kk[E,F,U,V,x_3,C]}{\bigl(C^h-EF-\gamma_2U^{2/\delta},\ x_3^n-F^\delta-\gamma_1UV\bigr)}.
\end{equation}
It is a normal Gorenstein domain of dimension four, and it is the sum of the spaces
\begin{align*}
\mathcal S_\epsilon=\{f\in A_0:\ fx_1=x_1f,\ fx_4=\epsilon x_4f\},\qquad \epsilon\in\langle\omega\rangle .
\end{align*}
Since $\mathcal S_\epsilon\mathcal S_{\epsilon'}\subseteq\mathcal S_{\epsilon\epsilon'}$, there is an automorphism $\sigma$ of $\mathcal S$ with $\sigma(f)=\epsilon f$ for $f\in\mathcal S_\epsilon$, that is, $\sigma(f)=x_4^{-1}fx_4$ in $Q(A_0)$. Then $Z(A_0)=\mathcal S_1=\mathcal S^\sigma$. When $\delta=1$, $\sigma$ is the identity and $\mathcal S=Z(A_0)$; when $\delta=2$, $\sigma$ acts by $E,F\mapsto-E,-F$ and fixes $U,V,x_3,C$.
\end{lemma}

\begin{proof}
From the relations of $A_0$,
\begin{align*}
x_1W_0=W_0x_1+(1-p^{-1})x_2^2,\qquad x_1x_2^2=p^{-2}x_2^2x_1,\qquad W_0x_2^2=p^2x_2^2W_0 .
\end{align*}
As $p^2$ has order $h$, the geometric sums for powers show that $E$ and $F$ commute with $x_1$ and satisfy $Ex_4=\omega x_4E$, $Fx_4=\omega x_4F$. The element $x_3$ is central, and $C$ is a nonzero multiple of the image of $Z'$ at $t=1$, also central. For $U$ and $V$, the inductions of Lemma~\ref{lem:extra-normal} also give, in $A$ (compare \cite[Lemma~2.2(1),(3)]{MP}),
\begin{align*}
X_1X_4^m&=r^{2m}X_4^mX_1+\frac{r^{2m}-s^{2m}}{r^2-s^2}X_4^{m-1}X_2-\frac{s^2(r^m-s^m)(r^{m-1}-s^{m-1})}{(r-s)(r^2-s^2)}X_4^{m-2}X_3,\\
X_4^mX_2&=s^{-2m}X_2X_4^m+(rs)^{-(m-1)}\bigl(1+p+\cdots+p^{m-1}\bigr)X_3X_4^{m-1}.
\end{align*}
At $(r,s)=(q,q^{-1})$ and $m=n$ we have $q^{2n}=p^n=1$ and $q^n=q^{-n}$, so all additive terms vanish, and together with Lemma~\ref{lem:extra-normal} this shows that $U$ and $V$ are central. The six generators commute: those in $\mathcal S_1$ are central, and $E,F$ commute with each other because $\Ad_E=\psi_{1,\omega}$ fixes $F$, whose second degree $2h$ is even.

Put $D=x_2^2$. Solving for the two products of $x_1$ and $W_0$ gives
\begin{align*}
x_1W_0=C-p^{-2}\eta_0D,\qquad W_0x_1=C-\eta_0D,
\end{align*}
so
\begin{align*}
x_1^hW_0^h=\prod_{j=0}^{h-1}\bigl(C-p^{-2(j+1)}\eta_0D\bigr)=C^h-\eta_0^{\,h}x_2^{2h}.
\end{align*}
For the quantum Weyl pair $x_2,x_4$ we have $x_4x_2=px_2x_4+x_3$ with $x_3$ central, and
\begin{align*}
\bigl(x_3+(p-1)x_2x_4\bigr)^n=x_3^n-(1-p)^nx_2^nx_4^n ;
\end{align*}
by induction $x_2^nx_4^n=p^{-n(n-1)/2}\prod_{j=0}^{n-1}(x_2x_4-[j]_px_3)$ with $[j]_p=(p^j-1)/(p-1)$, and $p^{n(n-1)/2}=(-1)^{n-1}$. These give the two relations in \eqref{eq:normal-CI}.

For generation, take a bihomogeneous element of some $\mathcal S_\epsilon$ and its largest PBW monomial $x_1^ix_2^jx_3^cx_4^m$ in the order by $(m,i,j,c)$; lower terms in the commutations have smaller $x_4$-degree. The leading commutations give $j\equiv m\pmod n$ and $i\equiv j\pmod h$, and $\epsilon=p^{i-j}$. The leading monomials of $E,F,U,V,x_3,C$ have exponents
\begin{align*}
(h,0,0,0),\ (0,h,0,h),\ (0,n,0,0),\ (0,0,0,n),\ (0,0,1,0),\ (1,1,0,1),
\end{align*}
and these generate the nonnegative solutions of the two congruences: subtract $\min(i,j,m)(1,1,0,1)$; if the remaining $m$ or $j$ is zero use $E,U,V$, and if the remaining $i$ is zero then $j,m$ are multiples of $h$ with difference a multiple of $n$, so use $F,U,V$. The corresponding product lies in the same sector, and subtracting a multiple of it lowers the leading term. Induction in the finite-dimensional bidegree gives generation.

If $\delta=1$, eliminating $F$ leaves $E(x_3^n-\gamma_1UV)-C^n+\gamma_2U^2$, primitive and linear in $E$. If $\delta=2$, eliminating $U$ leaves
\begin{equation}\label{eq:even-normal-hyper}
F^2-x_3^n+\frac{\gamma_1}{\gamma_2}(C^h-EF)V,
\end{equation}
primitive and linear in $V$. Both are irreducible, and the image contains the algebraically independent elements $x_1^n,x_2^n,x_4^n,x_3$, so the hypersurface maps isomorphically onto $\mathcal S$. In either case the singular locus is the union of the two coordinate lines on which only $E$, or only $V$, is nonzero; it has codimension three, so the hypersurface is normal by Serre's criterion, and it is Gorenstein. The statements on sectors and on $Z(A_0)$ follow from generation and from $Ex_4=\omega x_4E$, $Fx_4=\omega x_4F$.
\end{proof}

\begin{corollary}\label{cor:BMrelation}
Let $q\in\kk^\times$ be such that $p=q^2$ has order $n\geq3$, and put $L=x_1^n$. Then
\begin{align*}
Z\bigl(U_q^+(B_2)\bigr)\cong\frac{\kk[L,U,V,x_3,C]}{\bigl(L(x_3^n-\gamma_1UV)-(C^h-\gamma_2U^{2/\delta})^\delta\bigr)} .
\end{align*}
In the notation of \cite{BM}, $L$, $U$, $V$ and $x_3$ are $e_1^n$, $e_3^n$, $e_2^n$ and $z$, and $C$ is a nonzero multiple of the central element of degree $(2,2)$ in \cite[(9.1)]{BM}, which is $(1-p^{-2})^{-1}z'$ in the notation of \cite{AD}. So this is the only relation among the five generators of \cite[Theorem~9.2]{BM}, and $Z(U_q^+(B_2))$ is a hypersurface.
\end{corollary}

\begin{proof}
If $\delta=1$, then $h=n$, $L=E$ and $Z(A_0)=\mathcal S$ by Lemma~\ref{lem:normal-center-model}; the second relation in \eqref{eq:normal-CI} gives $F=x_3^n-\gamma_1UV$, and the first becomes the stated one. If $\delta=2$, $Z(A_0)$ is the fixed ring of $E,F\mapsto-E,-F$ on $\mathcal S$. Since $\mathcal S$ is generated by $E$ and $F$ over $\kk[U,V,x_3,C]$, the fixed ring is generated over it by $E^2=L$, $EF$ and $F^2$, and \eqref{eq:normal-CI} gives
\begin{align*}
EF=C^h-\gamma_2U,\qquad F^2=x_3^n-\gamma_1UV .
\end{align*}
So $Z(A_0)=\kk[L,U,V,x_3,C]$, and $E^2F^2=(EF)^2$ is the stated relation. In both cases the polynomial is linear in $L$. Its coefficients are coprime, because $x_3^n-\gamma_1UV$ is irreducible and involves $x_3$, while the other coefficient lies in $\kk[U,V,C]$ and is nonzero. Hence the polynomial is primitive and irreducible. The five generators span a domain of dimension four, hence the relation generates all relations.

For the comparison, $x_2=e_1e_2-q^2e_2e_1$ and $x_3=e_2x_2-q^2x_2e_2$ are the elements $e_3$ and $z$ of \cite[Section~2]{BM}. By the generation part of Lemma~\ref{lem:normal-center-model}, the central elements of bidegree $(2,2)$ are the multiples of $C$, because $L,U,V,x_3$ have bidegrees $(n,0),(n,n),(0,n),(1,2)$ and $n\geq3$. The element of \cite[(9.1)]{BM} is central, nonzero and of bidegree $(2,2)$.
\end{proof}

The bidegrees and the action of $\sigma$ are
\begin{equation}\label{eq:normal-weights}
\begin{array}{c|rrrrrr}
 &E&F&U&V&x_3&C\\\hline
 \deg_1&h&h&n&0&1&2\\
 \deg_2&0&2h&n&n&2&2\\
 \sigma&\omega&\omega&1&1&1&1
\end{array}
\end{equation}
Define commuting automorphisms $g_1,g_2$ of $\mathcal S$ by
\begin{equation}\label{eq:center-action}
\begin{array}{c|rrrrrr}
 &E&F&U&V&x_3&C\\\hline
 g_1&1&t^{2h}&t^n&t^n&t^2&t^2\\
 g_2&\omega t^h&\omega t^h&t^n&1&t&t^2
\end{array}
\end{equation}
and let $\mathcal H=\langle g_1,g_2\rangle$. On an element $f$ of bidegree $(a,b)$ in the sector $\mathcal S_\epsilon$, $g_1(f)=t^bf$ and $g_2(f)=t^a\epsilon f$; so $g_2$ is the bidegree character $t^a$ composed with $\sigma$. When $\delta=2$, $\sigma$ is not the restriction of $\psi_{1,\omega}$ to $\mathcal S$: the conjugation $\psi_{1,\omega}=\Ad_E$ of $A_0$ fixes $E$ and $F$, whose second degrees $0$ and $2h$ are even, while $\sigma$ records the sector of an element of $\mathcal S$.

\begin{theorem}\label{thm:center-model}
$Z(A)\cong\mathcal S^{\mathcal H}$, by the inverse of $\iota$ restricted to $\mathcal S^{\mathcal H}$.
\end{theorem}

\begin{proof}
Let $f\in A_0$ be bihomogeneous of degree $(a,b)$ and central in $A_0^c$. The twisted commutations with $x_1$ and $x_4$ say $fx_1=t^bx_1f$ and $fx_4=t^{-a}x_4f$. So $f$ is normal in $A_0$ and $\Ad_f$ fixes $Z(A_0)$, that is, $\Ad_f\in\Oz(A_0)=\langle\psi_{1,\omega}\rangle$ by Corollary~\ref{cor:oneparameter}. Hence $t^b=1$, and $f\in\mathcal S_\epsilon$ with $\epsilon=t^{-a}\in\langle\omega\rangle$; these are the conditions $g_1(f)=f$ and $g_2(f)=f$. Conversely these conditions make $f$ central in $A_0^c$.

For two such elements of degrees $(a,b)$ and $(a',b')$, $c((a,b),(a',b'))=t^{ab'}=1$ because $t^{b'}=1$. So the twisted product agrees with the product of $\mathcal S$ on $\mathcal S^{\mathcal H}$, and $\iota^{-1}$ restricts to an algebra isomorphism onto $Z(A)$.
\end{proof}

Put $d_E=\ord(\omega t^h)$ and $d_U=\ord(t^n)$. By \eqref{eq:center-action}, $E,F$ are eigenvectors with characters of order $d_E$ (note $t^{2h}=(\omega t^h)^2$), and $U,V$ with characters of order $d_U$.

\begin{corollary}\label{cor:center-basis}
$Z(A)$ is free over $\mathcal Q=\kk[E^{d_E},F^{d_E},U^{d_U},V^{d_U}]$. A basis is given by the monomials $E^eF^fU^uV^vx_3^cC^d$ with
\begin{gather*}
0\leq e,f<d_E,\quad 0\leq u,v<d_U,\quad 0\leq c<n,\quad 0\leq d<h,\\
t^{2hf+n(u+v)+2c+2d}=1,\qquad \omega^{e+f}t^{h(e+f)+nu+c+2d}=1 .
\end{gather*}
If $\mathcal B$ is this set of exponents, then
\begin{equation}\label{eq:center-Hilbert}
H_{Z(A)}(z)=\frac{\sum_{\mathcal B}z^{h(e+3f)+n(2u+v)+3c+4d}}{(1-z^{hd_E})(1-z^{3hd_E})(1-z^{2nd_U})(1-z^{nd_U})}.
\end{equation}
\end{corollary}

\begin{proof}
For a lexicographic order starting with $C,x_3$, the relations \eqref{eq:normal-CI} have coprime leading monomials $C^h$ and $x_3^n$, so they form a Gr\"obner basis and $\mathcal S$ is free over $\kk[E,F,U,V]$ on $x_3^cC^d$, $c<n$, $d<h$. Hence $\mathcal S$ is free over $\mathcal Q$ on the monomials with $e,f<d_E$, $u,v<d_U$, $c<n$, $d<h$. They are eigenvectors of $\mathcal H$, and by \eqref{eq:center-action} the fixed ones are those satisfying the two displayed conditions.
\end{proof}

Reducing products of basis elements with $C^h=EF+\gamma_2U^{2/\delta}$ and $x_3^n=F^\delta+\gamma_1UV$ gives a finite multiplication table, and so a finite presentation of $Z(A)$ for every admissible $(r,s)$.

\subsection{Gorenstein and regular centers}

\begin{lemma}\label{lem:canonical-inertia}
Let $S$ be a commutative affine connected graded normal Gorenstein domain over $\kk$ and $G$ a finite group of graded automorphisms. Let $G_1$ be the subgroup generated by the inertia groups of height-one primes, and assume that $S_1=S^{G_1}$ is Gorenstein. Then $S^G=S_1^{G/G_1}$ is Gorenstein if and only if $G/G_1$ acts trivially on a homogeneous generator of the canonical module of $S_1$.
\end{lemma}

\begin{proof}
$G_1$ is normal, since conjugation permutes inertia groups. Put $K=G/G_1$ and $B=S_1^K$. The inertia groups of height-one primes of $S_1$ in $K$ are images of inertia groups of $S$, which lie in $G_1$; so $\operatorname{Spec}S_1\to\operatorname{Spec}B$ is unramified in codimension one. Then $\omega_B\cong(\omega_{S_1})^K$, and since $S_1$ and $B$ are Cohen--Macaulay, $B$ is Gorenstein exactly when $\omega_B$ is free. If $K$ fixes a generator of $\omega_{S_1}$, that generator generates $\omega_B$. Conversely, a homogeneous generator of $\omega_B$ pulls back to a $K$-invariant element of $\omega_{S_1}$ which generates it at every height-one prime, because the extension is unramified there; by normality it generates $\omega_{S_1}$, and it differs from any homogeneous generator by a unit of $S_1$, that is, by a scalar.
\end{proof}

\begin{theorem}\label{thm:center-Gorenstein}
\begin{align*}
Z(A)\text{ is Gorenstein}&\iff N\mid n\ \text{and}\ (N\text{ or }n/N\text{ is odd}),\\
Z(A)\text{ is regular}&\iff N=n,
\end{align*}
and in the regular case $Z(A)$ is a polynomial ring in four variables.
\end{theorem}

\begin{proof}
Use the hypersurface presentations of $\mathcal S$ from Lemma~\ref{lem:normal-center-model}. A diagonal element fixes a divisor of $\operatorname{Spec}\mathcal S$ pointwise only if it scales exactly one coordinate: setting two coordinates to zero never kills every monomial of the equation, so the fixed locus of an element moving two coordinates has codimension at least two. An element of $\mathcal H$ scaling only one of $E,F,U,V$ would move one monomial of a relation in \eqref{eq:normal-CI} and fix another ($EF$ against $C^h$, $F^\delta$ and $UV$ against $x_3^n$, $U^{2/\delta}$ against $C^h$), so it would not preserve the relations. The only one-coordinate elements scale $x_3$ or $C$.

Let $a_z$ and $a_C$ be the orders of these two subgroups of $\mathcal H$. Their product is the inertia subgroup, and its fixed ring is the same hypersurface with $x_3,C$ replaced by $x_3^{a_z},C^{a_C}$, again normal and Gorenstein. For \eqref{eq:normal-CI} the sum of the bidegrees of the six variables minus those of the two equations is $(3,4)$, and after the reflection quotient it becomes
\begin{align*}
(3,4)+(a_z-1)(1,2)+(a_C-1)(2,2)=(a_z+2a_C,\ 2a_z+2a_C).
\end{align*}
For a complete intersection with a diagonal action the canonical character is the product of the characters of the variables divided by those of the equations (Koszul resolution); the automorphism $\sigma$ multiplies $E$ and $F$ by $\omega$ and fixes the remaining generators and both defining equations, so its contribution is $\omega^2=1$. So the canonical characters of $g_1,g_2$ are, up to a common inversion, $t^{2a_z+2a_C}$ and $t^{a_z+2a_C}$. By Lemma~\ref{lem:canonical-inertia}, $Z(A)$ is Gorenstein exactly when $N\mid a_z$ and $N\mid 2a_C$. Since $a_z\mid N$ and a reflection on $x_3$ must fix $x_3^n$, the first condition forces $a_z=N$ and $N\mid n$.

Now assume $N\mid n$. The element $g_1^ug_2^v$ acts on $x_3,C$ by $t^{2u+v},t^{2u+2v}$. If $n$ is odd, $E,F,U,V$ are fixed by all of $\mathcal H$, and $a_z=a_C=N$. If $n$ is even, $U,V$ are fixed and $E,F$ get $\lambda^v$ with $\lambda=-t^h\in\{1,-1\}$. Taking $v=-2u$ gives a $C$-only action and $a_C=N/\gcd(N,2)$; taking $u=-v$ gives a $z$-only action, with $a_z=N$ if $\lambda=1$ or $N$ is odd, and $a_z=N/2$ otherwise. So both divisibilities hold exactly when $N\mid n$ and $N$ is odd or $t^h=-1$, and for even $N\mid n$, $t^{n/2}=(-1)^{n/N}$.

For regularity put $m=n/N$ in the Gorenstein cases. With $\Xi=x_3^N$, the invariant ring is:
\begin{enumerate}
\item if $n$ is odd ($N$, $m$ odd), with $\Gamma=C^N$,
\begin{align*}
Z(A)\cong\kk[E,U,V,\Xi,\Gamma]/\bigl(E(\Xi^m-\gamma_1UV)-\Gamma^m+\gamma_2U^2\bigr);
\end{align*}
\item if $n$ is even and $N$ odd ($m$ even), with $\Gamma=C^N$ and $X=E^2$,
\begin{align*}
Z(A)\cong\kk[X,U,V,\Xi,\Gamma]/\bigl(X(\Xi^m-\gamma_1UV)-(\Gamma^{m/2}-\gamma_2U)^2\bigr);
\end{align*}
\item if $N$ is even ($m$ odd), with $\Gamma=C^{N/2}$,
\begin{align*}
Z(A)\cong\kk[E,F,V,\Xi,\Gamma]/\bigl(F^2-\Xi^m+(\gamma_1/\gamma_2)(\Gamma^m-EF)V\bigr).
\end{align*}
\end{enumerate}
In cases (1) and (3) the inertia quotient is already the invariant ring. In case (2) the remaining involution is $E,F\mapsto-E,-F$, and eliminating $EF$ and $F^2$ with \eqref{eq:normal-CI} gives the displayed equation. When $m=1$ the equation in (1) or (3) eliminates a variable and leaves a polynomial ring in four variables. When $m>1$ every equation has zero differential at the origin, so $Z(A)$ is singular. A regular ring is Gorenstein, so the non-Gorenstein cases give no further regular centers.
\end{proof}

So in this family $Z(A)$ is Gorenstein if and only if it is a complete intersection, and in fact a hypersurface or a polynomial ring. For $rs=1$ we have $N=1<n$, and the center is Gorenstein and singular; Gorensteinness also follows from the Calabi--Yau property (Corollary~\ref{cor:nakoz}(1)).

\subsection{Examples}

\begin{example}\label{ex:table}
With $\zeta_\ell$ a primitive $\ell$th root of unity:
\begin{center}
\begin{tabular}{@{}cccccc@{}}
\toprule
$(r,s)$ & $N$ & $n$ & $\Oz(A)$ & $A^{\Oz(A)}$ AS-Gorenstein & $Z(A)$\\
\midrule
$(\zeta_8,\zeta_8^3)$ & 2 & 4 & $\mu_2$ & yes & not Gorenstein\\
$(\zeta_{12},\zeta_{12}^3)$ & 3 & 6 & $\mu_6\times\mu_3$ & no & Gorenstein, singular\\
$(\zeta_{12},\zeta_{12}^5)$ & 2 & 3 & $\mu_2\times\mu_2$ & no & not Gorenstein\\
$(\zeta_{12},\zeta_{12}^9)$ & 6 & 3 & $\mu_6\times\mu_6$ & no & not Gorenstein\\
$(\zeta_9,\zeta_9^2)$ & 3 & 9 & $\mu_3\times\mu_3$ & no & Gorenstein, singular\\
$(\zeta_5,\zeta_5^2)$ & 5 & 5 & $\mu_5\times\mu_5$ & no & polynomial\\
$(\zeta_7,\zeta_7^{-1})$ & 1 & 7 & $1$ & yes & Gorenstein, singular\\
\bottomrule
\end{tabular}
\end{center}
The fifth column is Corollary~\ref{cor:ozgorenstein} ($t^\delta=1$) and the last one is Theorem~\ref{thm:center-Gorenstein}. The first two rows show that the two Gorenstein conditions are independent (Corollary~\ref{cor:independent}); the center for the second row is computed in Proposition~\ref{prop:center12}.
\end{example}

We look at the second row in detail.

Let $r=\zeta_{12}$ and $s=\zeta_{12}^3$. Then $t=\zeta_{12}^4$ has order $N=3$ and $p=\zeta_{12}^{-2}$ has order $n=6$, so $\delta=2$, $h=3$ and $p^h=-1$. Corollary~\ref{cor:closed} gives
\begin{align*}
\Oz(A)\cong\langle\zeta_{12}^4,-1\rangle\times\langle\zeta_{12}^8\rangle\cong\mu_6\times\mu_3,\qquad (\PIdeg A)^2=18\cdot18,
\end{align*}
so $\PIdeg A=18$, in agreement with \cite{MP}. Since $t^2\neq1$, $A^{\Oz(A)}$ is not AS-Gorenstein, and $\Gor\cong\mu_6$. The element of Theorem~\ref{thm:strict} can be taken to be $X_1^3$: the generators of $\Oz(A)$ act on $X_1$ by $t^{-2}$, $t^{-2}$, $1$ and $s^{-12}=1$, so $X_1^3$ is fixed, while Lemma~\ref{lem:extra-normal} gives $X_1^3X_4=r^6X_4X_1^3=-X_4X_1^3$.

\begin{proposition}\label{prop:center12}
Put $X=X_1^6$, $U=X_2^6$, $V=X_4^6$, $L=X_3^3$ and
\begin{align*}
M=\Bigl(\frac{Z'}{1-p^{-2}}\Bigr)^3-\Bigl(\frac{p}{p+1}\Bigr)^3X_2^6 .
\end{align*}
These generate $Z(A)$, and
\begin{align*}
Z(A)\cong\kk[X,U,V,L,M]/\bigl(M^2-X(L^2-UV)\bigr),\qquad H_{Z(A)}(z)=\frac{1-z^{24}}{(1-z^6)^2(1-z^9)(1-z^{12})^2}.
\end{align*}
Its singular locus is $\{X=M=0,\ UV=L^2\}\cup\{U=V=L=M=0\}$. So $Z(A)$ is Gorenstein and singular, while $A^{\Oz(A)}$ is not AS-Gorenstein.
\end{proposition}

\begin{proof}
Here case (2) of Theorem~\ref{thm:center-Gorenstein} applies with $m=2$, and $\gamma_1=(1-p)^6=1$ because $p$ is a primitive sixth root of unity. Replacing $\Gamma$ by $M+\gamma_2U$ gives the equation. Under $\iota$, $X_2\mapsto tx_2$, $X_3\mapsto tx_3$ and $Z'\mapsto t^3(1-p^{-2})C$; since $t^3=1$, the displayed elements are the images of $E^2$, $U$, $V$, $\Xi$ and $\Gamma-\gamma_2U$ with no further scalars. The Jacobian equations are $M=0$, $L^2=UV$ and $XL=XU=XV=0$, which give the two components.
\end{proof}

\begin{corollary}\label{cor:independent}
Neither Gorensteinness of $Z(A)$ nor AS-Gorensteinness of $A^{\Oz(A)}$ implies the other.
\end{corollary}

\begin{proof}
For $(r,s)=(\zeta_8,\zeta_8^3)$, $n=4$ and $N=2$, so $Z(A)$ is not Gorenstein by Theorem~\ref{thm:center-Gorenstein}, while $A^{\Oz(A)}$ is AS-Gorenstein by Corollary~\ref{cor:ozgorenstein}. Proposition~\ref{prop:center12} gives the reverse behavior.
\end{proof}

\end{document}